\documentclass[11pt,a4paper,twoside]{article}

\usepackage[notext]{kpfonts}
\usepackage[T1]{fontenc}
\usepackage[utf8]{inputenc}
\usepackage{lmodern}
\usepackage{microtype}
\usepackage[a4paper,margin=30mm,headheight=14pt]{geometry}
\usepackage{amsmath,amssymb,amsthm,mathtools}
\usepackage{verbatim}
\usepackage[all]{xy}
\usepackage[shortlabels]{enumitem}
\usepackage{dsfont}
\usepackage{fancyhdr}
\usepackage{xcolor}
\usepackage{booktabs}
\usepackage{tabularx}
\newcolumntype{L}{>{\raggedright\arraybackslash}X}

\usepackage[titles]{tocloft}
\usepackage[colorlinks=true,linkcolor=blue!55!black,citecolor=blue!55!black,
            urlcolor=blue!55!black, backref=page]{hyperref}
\usepackage{aliascnt}
\usepackage[capitalise,nameinlink,noabbrev]{cleveref}

\newtheorem{thm2}{Theorem}
\newtheorem{thm}{Theorem}[section]
\newaliascnt{cor}{thm}\newtheorem{cor}[cor]{Corollary}\aliascntresetthe{cor}
\newaliascnt{lem}{thm}\newtheorem{lem}[lem]{Lemma}\aliascntresetthe{lem}
\newaliascnt{prop}{thm}\newtheorem{prop}[prop]{Proposition}\aliascntresetthe{prop}
\newaliascnt{conj}{thm}\newtheorem{conj}[conj]{Conjecture}\aliascntresetthe{conj}
\theoremstyle{definition}
\newaliascnt{defn}{thm}\newtheorem{defn}[defn]{Definition}\aliascntresetthe{defn}
\newaliascnt{rmk}{thm}\newtheorem{rmk}[rmk]{Remark}\aliascntresetthe{rmk}

\crefname{thm}{Theorem}{Theorems}
\crefname{thm2}{Theorem}{Theorems}
\crefname{prop}{Proposition}{Propositions}
\crefname{lem}{Lemma}{Lemmas}
\crefname{cor}{Corollary}{Corollaries}
\crefname{defn}{Definition}{Definitions}
\crefname{rmk}{Remark}{Remarks}
\crefname{table}{Table}{Tables}
\crefname{appendix}{Appendix}{Appendices}
\crefname{conj}{Conjecture}{Conjectures}
\AddToHook{cmd/appendix/after}{\crefalias{section}{appendix}\crefalias{subsection}{subappendix}\crefalias{subsubsection}{subsubappendix}}
\crefformat{equation}{#2(#1)#3}
\Crefformat{equation}{#2(#1)#3}
\crefmultiformat{equation}{#2(#1)#3}{ and~#2(#1)#3}{, #2(#1)#3}{ and~#2(#1)#3}
\Crefmultiformat{equation}{#2(#1)#3}{ and~#2(#1)#3}{, #2(#1)#3}{ and~#2(#1)#3}
\crefrangeformat{equation}{#3(#1)#4--#5(#2)#6}
\crefformat{section}{#2\S#1#3}
\Crefformat{section}{#2\S#1#3}
\crefmultiformat{section}{#2\S\S#1#3}{ and~#2#1#3}{, #2#1#3}{ and~#2#1#3}
\Crefmultiformat{section}{#2\S\S#1#3}{ and~#2#1#3}{, #2#1#3}{ and~#2#1#3}
\crefformat{subsection}{#2\S#1#3}
\Crefformat{subsection}{#2\S#1#3}
\crefmultiformat{subsection}{#2\S\S#1#3}{ and~#2#1#3}{, #2#1#3}{ and~#2#1#3}
\Crefmultiformat{subsection}{#2\S\S#1#3}{ and~#2#1#3}{, #2#1#3}{ and~#2#1#3}
\crefformat{subsubsection}{#2\S#1#3}
\Crefformat{subsubsection}{#2\S#1#3}
\crefmultiformat{subsubsection}{#2\S\S#1#3}{ and~#2#1#3}{, #2#1#3}{ and~#2#1#3}
\Crefmultiformat{subsubsection}{#2\S\S#1#3}{ and~#2#1#3}{, #2#1#3}{ and~#2#1#3}
\crefformat{subappendix}{#2\S#1#3}
\Crefformat{subappendix}{#2\S#1#3}
\crefmultiformat{subappendix}{#2\S\S#1#3}{ and~#2#1#3}{, #2#1#3}{ and~#2#1#3}
\Crefmultiformat{subappendix}{#2\S\S#1#3}{ and~#2#1#3}{, #2#1#3}{ and~#2#1#3}
\crefformat{subsubappendix}{#2\S#1#3}
\Crefformat{subsubappendix}{#2\S#1#3}
\crefmultiformat{subsubappendix}{#2\S\S#1#3}{ and~#2#1#3}{, #2#1#3}{ and~#2#1#3}
\Crefmultiformat{subsubappendix}{#2\S\S#1#3}{ and~#2#1#3}{, #2#1#3}{ and~#2#1#3}

   \DeclareMathOperator{\Hom}{Hom}
\DeclareMathOperator{\Gr}{Gr}     \DeclareMathOperator{\LG}{LG}
\DeclareMathOperator{\Sing}{Sing} \DeclareMathOperator{\Sym}{Sym}
     \DeclareMathOperator{\Pic}{Pic}
\DeclareMathOperator{\Bl}{Bl}     \DeclareMathOperator{\pr}{pr}
     
\DeclareMathOperator{\Cl}{Cl}     
\DeclareMathOperator{\Fl}{Fl}     \DeclareMathOperator{\PGL}{PGL}

\DeclareMathOperator{\id}{id}

\newcommand{\IC}{\ensuremath\mathbb{C}}
\newcommand{\IQ}{\ensuremath\mathbb{Q}}
\newcommand{\IZ}{\ensuremath\mathbb{Z}}
\newcommand{\IP}{\ensuremath\mathbb{P}}

\newcommand{\CH}{\ensuremath\mathrm{CH}}
\newcommand{\h}{\ensuremath\mathfrak{h}}
\newcommand{\unit}{\ensuremath\mathds{1}}
\newcommand{\calS}{\ensuremath\mathcal{S}}
\newcommand{\calL}{\ensuremath\mathcal{L}}

\newcommand{\calU}{\ensuremath\mathcal{U}}

\newcommand{\calG}{\ensuremath\mathcal{G}}

\newcommand{\calO}{\ensuremath\mathcal{O}}

\newcommand{\calI}{\ensuremath\mathcal{I}}
\newcommand{\calT}{\ensuremath\mathcal{T}}
\newcommand{\calZ}{\ensuremath\mathcal{Z}}

\newcommand{\calN}{\ensuremath\mathcal{N}}

\newcommand{\calW}{\mathcal W}

\newcommand{\tr}{\ensuremath\mathrm{tr}}
\newcommand{\alg}{\ensuremath\mathrm{alg}}
\renewcommand{\hom}{\ensuremath\mathrm{hom}}
\newcommand{\Hdg}{\ensuremath\mathrm{Hdg}}
\newcommand{\prim}{\ensuremath\mathrm{prim}}
\newcommand{\w}{\wedge}
\newcommand{\Ap}{\ensuremath A^{\perp}}
\newcommand{\FH}{\ensuremath F_{H}}
\newcommand{\chow}{\ensuremath\mathrm{CH}}
\DeclareMathOperator{\Span}{span}

\AtBeginDocument{%
	\def\MR#1{}
}

\newif\ifHideFoot
\HideFoottrue
\HideFootfalse

\ifHideFoot

\newcommand{\Carlo}[1]{}
\newcommand{\Charles}[1]{}
\newcommand{\Robert}[1]{}

\else 

\newcommand{\marg}[1]{\normalsize{{
			\color{red}\footnote{{\color{blue}#1}}}{\marginpar[\vskip
			-.25cm{\color{red}\hfill$\Rightarrow$\tiny\thefootnote}]{\vskip
				-.2cm{\color{red}$\Leftarrow$\tiny\thefootnote}}}}}
\newcommand{\Carlo}[1]{\marg{(Carlo) #1}}
\newcommand{\Charles}[1]{\marg{(Charles) #1}}
\newcommand{\Robert}[1]{\marg{(Robert) #1}}

\fi

\title{\textbf{Chow groups of surfaces of lines\linebreak  in Gushel--Mukai fourfolds}}
\author{Robert Laterveer, Carl Mazzanti, Charles Vial}
\date{ }

\begin{document}

\maketitle

\begin{abstract}
	A smooth double hyperplane section of a double EPW sextic splits motivically, under the covering involution, into an invariant part and an anti-invariant part which is of K3~type.
	Motivated by the work of Huybrechts on the surface of lines meeting a fixed line in a cubic fourfold, we show that push-forward identifies the anti-invariant zero-cycles of the section with those of the double EPW sextic.
	We also study the invariant zero-cycles and the products of anti-invariant divisors of the section.
	The proof of the main result involves identifying a general double hyperplane section with a surface of lines in a Gushel--Mukai fourfold, and then relating lines and conics in dual Gushel--Mukai fourfolds.
\end{abstract}

\renewcommand{\thefootnote}{}
\null
\renewcommand{\thefootnote}{\arabic{footnote}}

\vspace{-10pt}
{\small\setlength{\parskip}{0pt}\tableofcontents}

\section{Introduction}\label{S:intro}
Beauville and Voisin \cite{BV} showed that, on a K3 surface, the intersection of any two divisors is a multiple of a canonical zero-cycle of degree~$1$.
In higher dimension, the splitting conjecture of Beauville \cite{Beauville-splitting} predicts that the conjectural Bloch--Beilinson filtration on the Chow ring of a \emph{hyper-K\"ahler variety}, \emph{i.e.}, of a projective irreducible holomorphic symplectic manifold, splits canonically.
In particular, for a hyper-K\"ahler fourfold~$X$, the Chow group $\CH_0(X)$ of zero-cycles with rational coefficients should decompose canonically as
$$\CH_0(X) = \CH_0(X)_{(0)} \oplus \CH_0(X)_{(2)} \oplus \CH_0(X)_{(4)},$$
where $\CH_0(X)_{(0)}$ is spanned by a distinguished class, $\CH_0(X)_{(2)}$ is governed by the holomorphic $2$-forms of~$X$, and $\CH_0(X)_{(4)}$ is governed by the holomorphic $4$-forms of~$X$\,; see \cite[Conj.~2]{Vial-birational} for a precise formulation.
For the Fano variety $F$ of lines on a cubic fourfold, such a decomposition was constructed by Shen and Vial \cite{SV}.
Huybrechts~\cite{Huy23} studied this decomposition from the point of view of the surface $F_{L_0}\subset F$ of lines meeting a fixed general line~$L_0$.
This surface of general type carries an involution, whose quotient is a quintic surface with $16$ nodes, and its anti-invariant half resembles a K3 surface \cite{Huy21}.
Huybrechts investigated the K3 nature of this anti-invariant half and showed in particular that the composition $\CH_0(F_{L_0})\to\CH_0(F)\twoheadrightarrow\CH_0(F)_{(2)}$ maps the anti-invariant zero-cycles of $F_{L_0}$ isomorphically onto $\CH_0(F)_{(2)}$ \cite[Thm.~1.1(ii)]{Huy23}.

The aim of this paper is to show that, at the cost of a more intricate geometry, this picture takes a particularly simple form for the double EPW sextics of O'Grady \cite{OG-EPW}, which form another locally complete family of hyper-K\"ahler fourfolds of $\mathrm{K3}^{[2]}$-type.
There, the decomposition is  given by the anti-symplectic covering involution \cite[Rem.~4.8]{Vial-birational},
and  the role of $F_{L_0}$ is played by any smooth double hyperplane section.

\subsection{Double hyperplane sections of double EPW sextics}
Let $X$ be a double EPW sextic\,;
it comes with a double cover $f\colon X\to Z$ of a sextic hypersurface $Z\subset\IP^5$ with covering involution~$\iota$, and with the polarisation $h\coloneqq f^\ast\calO_Z(1)$\,; see~\cref{SS:EPW}.
The class $o_X\coloneqq\frac{1}{12}h^4$ plays the role of the Beauville--Voisin class \cite{Ferretti, LV, Laterveer-BV}, and the expected splitting of the conjectural Bloch--Beilinson filtration is given by
$$\CH_0(X)_{(0)} = \IQ\,o_X,\qquad \CH_0(X)_{(2)} = \CH_0(X)^-,\qquad \CH_0(X)_{(4)} = \CH_0(X)^+_\hom,$$
where a superscript $\pm$ denotes the eigenspaces of~$\iota$\,; indeed, $\iota$ acts as $-1$ on $H^{2,0}(X)$ and trivially on $H^{4,0}(X)$.

The members of $|h|$ are the preimages under $f$ of the hyperplanes of~$\IP^5$\,; in particular, they are $\iota$-invariant.
By a \emph{double hyperplane section} of $X$ we mean the intersection $S = D_1\cap D_2$ of two distinct members of $|h|$, \emph{i.e.}, the preimage under $f$ of a codimension-$2$ linear subspace $\Lambda\subset\IP^5$.
Assume that $S$ is smooth.
Then $S$ is a regular surface of general type, with $K_S = 2h|_S$ and $p_g(S) = 11$. The surface $S$ is stable under~$\iota$, and its quotient $S/\iota = Z\cap\Lambda$ is a sextic surface with $40$ nodes and geometric genus~$10$.
Hence $H^{2,0}(S)^-$ is one-dimensional, spanned by the restriction of the symplectic form of~$X$.
The generalised Bloch conjecture predicts that the push-forward $j_\ast\colon\CH_0(S)^-\to\CH_0(X)^-$ along the inclusion $j\colon S\hookrightarrow X$ is injective.
Our first main result confirms this.

\begin{thm2}[\cref{T:FH}]\label{T:FH-intro}
	Let $X$ be a double EPW sextic and let $j\colon S\hookrightarrow X$ be a smooth double hyperplane section.
	Then
	$$j_\ast\colon\CH_0(S)^-\stackrel{\sim}{\longrightarrow}\CH_0(X)^-$$
	is an isomorphism.
\end{thm2}

Thus every anti-invariant zero-cycle on $X$ is supported on~$S$, and the image of $\CH_0(S)^-$ in $\CH_0(X)$ is $\CH_0(X)_{(2)}$, whatever the choice of~$S$.
For cubic fourfolds, in contrast, the image of $\CH_0(F_{L_0})^-$ is not contained in $\CH_0(F)_{(2)}$ when $L_0$ is very general \cite[Thm.~1.1(ii)]{Huy23}.
The surjectivity of $j_\ast$ is formal\,: we have $j_\ast j^\ast = h^2\cdot{}$, and there is a correspondence $I\in\CH^2(X\times X)$ such that $h^2\cdot I_\ast$ acts as a non-zero multiple of the identity on $\CH_0(X)^-$ \cite[Thm.~12.5]{FLMV}\,; see \cref{SS:mainFH}.
The content of \cref{T:FH-intro} is the injectivity of~$j_\ast$.

\medskip

On the invariant part, $j_\ast$ maps $\CH_0(S)^+_\hom = \CH_0(S/\iota)_\hom$ to $\CH_0(X)^+_\hom = \CH_0(X)_{(4)}$.
As in the case of cubic fourfolds \cite[Thm.~1.1(i)]{Huy23},  we have\,:

\begin{thm2}[\cref{T:nonzero} and \cref{R:Rem1.3}]\label{T:inv-intro}
	Let $X$ be a double EPW sextic.
	For a very general double hyperplane section $j\colon S\hookrightarrow X$, the push-forward
	$$j_\ast\colon\CH_0(S)^+_\hom\longrightarrow\CH_0(X)^+_\hom$$
	is non-zero.
	Moreover, as $S$ runs through the smooth double hyperplane sections of $X$, the images of these maps span $\CH_0(X)^+_\hom$.
\end{thm2}

In particular, as already observed in \cite[Rem.~1.3]{Huy23} for cubic fourfolds, the fourfold~$X$ does not single out the anti-invariant half of~$S$.

\subsection{Products of anti-invariant divisors}
Huybrechts asked whether the anti-invariant half of the surface $F_{L_0}$ shares with K3 surfaces the property  that the intersections of any two divisors are proportional in the Chow group of zero-cycles.
He showed that the products of the primitive anti-invariant divisors of $F_{L_0}$, which are exactly the restrictions of the primitive divisors of~$F$, are all proportional in $\CH_0(F)$ to a distinguished class  depending on~$L_0$ \cite[Thm.~1.2]{Huy23}, and that this does not extend to all anti-invariant divisors \cite[Rem.~4.8]{Huy23}.

In our situation, the primitive divisors of $X$ are its anti-invariant divisors\,; they restrict injectively to~$S$, and $\CH^1(X)^-$ is non-zero if and only if the Picard rank $\rho(X)$ is at least~$2$.
In contrast to the case of cubic fourfolds, every anti-invariant divisor of $S$ is primitive, and not all of them are restricted from~$X$\,: the orthogonal complement of $j^\ast H^2(X,\IQ)^-$ in $H^2(S,\IQ)^-$ has rank~$6$ and is spanned by classes of divisors, which for $(X,S)$ general arise from a quartic del Pezzo surface in a Gushel--Mukai fourfold attached to $(X,S)$\,; see \cref{SS:divisors}.

\begin{thm2}[\cref{L:Thm1.2}, \cref{P:not-all-o} and \cref{R:twodim}]\label{T:prod-intro}
	Let $X$ be a double EPW sextic and let $j\colon S\hookrightarrow X$ be a smooth double hyperplane section.
	\begin{enumerate}[(i)]
		\item For all $D\in\CH^1(S)^-$ and all $\delta\in\CH^1(X)^-$, the zero-cycle $j_\ast(D\cdot j^\ast\delta)$ is a multiple of~$o_X$ in $\CH_0(X)$.
		\item Assume that $X$ is general and that $S$ is very general, and that $\rho(X)\geq 2$. Then the image of the composition
		$$\CH^1(S)^-\otimes\CH^1(S)^-\stackrel{\cdot}{\longrightarrow}\CH_0(S)\stackrel{j_\ast}{\longrightarrow}\CH_0(X)$$
		has dimension at least~$2$\,; in particular, the intersection products of anti-invariant divisors on $S$ are not all proportional in $\CH_0(S)$.
	\end{enumerate}
\end{thm2}

Part~(i) is the analogue of \cite[Thm.~1.2]{Huy23}, and follows from \cite{CMP} and \cite[Thm.~3.1]{BL}.
Part~(ii) shows that the statement of \cite[Thm.~1.2]{Huy23} does not hold verbatim for~$S$, and that one of the two anti-invariant divisors must be the restriction of a divisor on~$X$.
Since the product of two anti-invariant divisors is $\iota$-invariant, its push-forward lies in $\CH_0(X)_{(0)}\oplus\CH_0(X)_{(4)}$\,; part~(ii) thus shows that its component in $\CH_0(X)_{(4)}$ can be non-zero.
The proof of part~(ii) relies on an explicit computation\,: in \cref{P:anti-invariant-intersection}, we express the push-forward to $X$ of the products of the six additional classes in terms of $o_X$ and of the classes $[x]+[\iota(x)]$, for $16$ distinguished points $x\in S$ corresponding to the lines of the del Pezzo surface.

\subsection{Gushel--Mukai fourfolds and the strategy of the proof}
The proof of \cref{T:FH-intro} relies on the geometry of Gushel--Mukai fourfolds.
An (ordinary) \emph{Gushel--Mukai fourfold} is a smooth dimensionally transverse intersection of the Grassmannian $\Gr(2,5)\subset\IP^9$ with a hyperplane and a quadric.
Debarre and Kuznetsov \cite{DK-class} attach to a Gushel--Mukai fourfold $Y$ a Lagrangian subspace $A\subset\w^3V_6$, where $V_6$ is a $6$-dimensional vector space, and thereby an EPW sextic and its double cover~$X$\,; two Gushel--Mukai fourfolds are called \emph{period partners} if they have the same Lagrangian subspace, and a Gushel--Mukai fourfold $Y^\vee$ is called \emph{dual} to $Y$ if its Lagrangian subspace is the annihilator $\Ap\subset\w^3V_6^\vee$ of~$A$.

Let $(X,S)$ be general.
Then $S$ is isomorphic to a surface of lines on a Gushel--Mukai fourfold $Y$ with associated double EPW sextic~$X$, namely the surface of lines contained in the fibres of a conic bundle over~$\IP^3$ whose total space is the blow-up of $Y$ along a quartic del Pezzo surface \cite{DK-linear, BFKKMMT}.
On the other hand, the conics on a Gushel--Mukai fourfold $Y^\vee$ dual to $Y$ are parametrised, away from two points of~$X$, by a $\IP^1$-fibration over~$X$ \cite{IM, DK24}.
We obtain a diagram
$$\xymatrix{
	\CH_0(S)^-\ar[r]^{j_\ast}\ar[d] & \CH_0(X)^-\ar[d]\\
	\CH_1(Y)_\hom\ar[r]^{\varphi_\ast} & \CH_1(Y^\vee)_\hom
}$$
in which the left vertical map is induced by the universal line and is an isomorphism by Shen's Prym construction for conic bundles \cite[\S 6]{Shen}, and the right vertical map is induced by the universal conic and is an isomorphism by a theorem of Zhang \cite[Prop.~5.4]{Zhang}\,; see also \cite[Thm.~12.5]{FLMV}.
The bottom map is induced by the birational map $\varphi\colon Y\dashrightarrow Y^\vee$ of Debarre and Kuznetsov \cite[\S 4.5]{DK-class}, which is defined when $Y^\vee$ is suitably chosen among the duals of~$Y$.
We show in \cref{S:dual} that, after blowing up two lines on each side, $\varphi$ is resolved by two small contractions onto a common normal fourfold\,; the theorem of de Cataldo and Migliorini on the motives of small resolutions \cite{dCM} then implies that $\varphi_\ast$ is an isomorphism.
The heart of the proof of \cref{T:FH-intro} is the commutativity of the diagram.
We show in \cref{S:FH} that $\varphi$ sends a general line of $Y$ to a conic of~$Y^\vee$, and that the point of $X$ parametrising this conic is the point of $S$ corresponding to the line (\cref{P:normalize}).
This establishes \cref{T:FH-intro} for $(X,S)$ general, and a standard spreading argument \cite[Lem.~2.2]{FLMV} extends it to all smooth double hyperplane sections of all double EPW sextics.

The analysis of the birational map $\varphi\colon Y\dashrightarrow Y^\vee$ has the following consequence, of independent interest.

\begin{thm2}[\cref{C:transc} and \cref{C:partners}]\label{T:GM-intro}
	Let $Y$ and $Y^\vee$ be dual Gushel--Mukai fourfolds, general among those related by the birational map $\varphi\colon Y\dashrightarrow Y^\vee$ of Debarre and Kuznetsov.
	Then the closure of the graph of $\varphi$ induces an isomorphism
	$$t(Y)\stackrel{\sim}{\longrightarrow}t(Y^\vee)$$
	of transcendental motives as quadratic space objects, and in particular an isomorphism $\varphi_\ast\colon\CH_1(Y)_\hom\stackrel{\sim}{\longrightarrow}\CH_1(Y^\vee)_\hom$.
\end{thm2}

Here, quadratic space objects are understood in the sense of Fu and Vial \cite[\S 2.3]{FuVial}.
Fu and Moonen \cite[Thm.~8.2]{FuMoonen} had shown, using the equivalence of Kuznetsov components of \cite{KP-cones}, that dual Gushel--Mukai fourfolds have isomorphic Chow motives in degree~$4$\,; \cref{T:GM-intro} in the form of \cref{C:partners} provides an isomorphism, which is moreover compatible with the intersection pairings. Finally, let us mention that \cref{C:partners} also provides an isomorphism $t(Y_1) \cong t(Y_2)$ as quadratic space objects for any two general period partner Gushel--Mukai fourfolds.

\subsection{Structure of the paper}

We begin by recalling the definitions of double EPW sextics and Gushel--Mukai fourfolds and the results we need in \cref{S:GM}.
In \cref{S:dual} we recall Debarre and Kuznetsov's construction of the birational map between Gushel--Mukai fourfolds and prove \cref{T:GM-intro}.
We then study the geometry of surfaces of lines on Gushel--Mukai fourfolds in \cref{S:FH}, before using it to prove \cref{T:FH-intro} in~\cref{S:motives}.
Finally, we prove \cref{T:inv-intro} in \cref{S:Huy} and \cref{T:prod-intro} in \cref{SS:divisors}. We conclude with \cref{S:conj}, where we propose a conjecture that takes into account the  expected splitting of the Bloch--Beilinson filtration on zero-cycles, for hyper-K\"ahler varieties of any dimension.
The geometry involved in the proofs requires many assumptions on the involved double EPW sextics and Gushel--Mukai fourfolds, which we collect and prove can be assumed simultaneously in \cref{A:generality}.

\subsection{Notation and conventions}
We work over $\IC$. Chow groups, cohomology groups and motives are taken with rational coefficients\,; $\CH_k$ denotes cycles of dimension $k$ and $\CH^k$ cycles of codimension $k$, and $\CH_*(X)_\hom$ the homologically trivial cycles. 
For a variety with an involution $\iota$, a superscript $\pm$ denotes the eigenspaces of $\iota_*$. A property holds for a \emph{general} point of an irreducible variety if it holds outside a proper closed subset, and for a \emph{very general} point if it holds outside a countable union of proper closed subsets. Throughout, $V_6$ is a once and for all fixed $6$-dimensional complex vector space. Outside \cref{A:generality}, we omit the Lagrangian subspace $A\subset\w^3V_6$ from the notation for the associated EPW sextic $Z$, double EPW sextic~$X$ and Gushel--Mukai fourfolds $Y$, and we write $Z^\vee$, $X^\vee$ and $Y^\vee$ for the corresponding objects associated with $\Ap \subseteq \w^3V_6^\vee$\,; thus a general double EPW sextic means the double EPW sextic associated with a general $A$.
The double hyperplane section of $X$ cut out by $\IP(V_4)\subset\IP(V_6)$, for a $4$-dimensional subspace $V_4\subset V_6$, is denoted $X_{V_4}$\,; it is the surface denoted $S$ in this introduction.

\subsection{Acknowledgements} This project started in January 2025 when R.L.\ visited Bielefeld University.
The research of C.M.\ and Ch.V.\ was funded by the Deutsche Forschungsgemeinschaft (DFG, German Research Foundation) -- Project-ID~491392403 -- TRR~358.

\subsection{AI disclosure} 
All results of this paper were obtained without the use of AI. 
However, we benefited from the assistance of Claude Opus 5.5 to keep track of the generality assumptions used to make all the geometric arguments work. 
We also used AI tools for copy-editing purposes and for proofreading.
During the proofreading process, Claude Opus 5.5 suggested the argument using characters in the proof of \cref{P:anti-invariant-intersection}, which shortened our previous proof involving lengthier ad hoc calculations.

\section{Gushel--Mukai fourfolds, EPW sextics and double EPW sextics}\label{S:GM}

We collect the main results needed regarding Gushel--Mukai fourfolds and double EPW sextics.
Beyond the original works of O'Grady~\cite{OG-EPW, OG-dual} and Debarre--Kuznetsov~\cite{DK-class}, 
we refer to the survey~\cite{Debarre-survey} for a convenient entry point.

\subsection{EPW sextics and double EPW sextics}\label{SS:EPW}
The wedge product $\w^3V_6\otimes\w^3V_6\to\w^6V_6\cong\IC$ is a symplectic form on the $20$-dimensional space $\w^3V_6$, and we write $\LG(\w^3V_6)$ for the Lagrangian Grassmannian of its $10$-dimensional isotropic subspaces, a smooth projective variety of dimension $55$. 
For a non-zero vector $v\in V_6$, the subspace $F_v \coloneqq  v\w(\w^2V_6)$ is Lagrangian. Given $A\in\LG(\w^3V_6)$, Eisenbud, Popescu and Walter~\cite{EPW} consider the degeneracy loci
$$Z^{\ge k} \coloneqq  \big\{[v]\in\IP(V_6) \ \big\vert\ \dim(A\cap F_v)\ge k\big\}, \qquad Z^k \coloneqq  Z^{\ge k}\setminus Z^{\ge k+1},$$
and the \emph{EPW sextic} $Z \coloneqq  Z^{\ge 1}$\,; when $Z\neq\IP(V_6)$ it is a sextic hypersurface. A vector of $\w^3V_6$ is \emph{decomposable} if it is of the form $v_1\w v_2\w v_3$. 
Following O'Grady~\cite[Def.~2.5]{OG-EPW} we let $\LG(\w^3V_6)_0$ be the dense open subset of $\LG(\w^3V_6)$ consisting of Lagrangian subspaces $A$ containing no non-zero decomposable vector and such that $Z^{\ge 3}=\varnothing$. 
For $A\in\LG(\w^3V_6)_0$, the EPW sextic $Z$ is an integral sextic hypersurface whose singular locus is the smooth integral surface $S_A\coloneqq Z^{\ge 2}$ of degree $40$ \cite[Thm.~B.2]{DK-class}.
At every point of $S_A$ the analytic germ of $Z$ is isomorphic to the product of a smooth $2$-dimensional germ with an $A_1$-surface singularity \cite[Prop.~2.8]{OG-EPW}.
O'Grady~\cite[\S 4 and Thm.~1.1]{OG-EPW} constructed a double cover $f\colon X\to Z$ branched exactly along $S_A$, whose total space $X$ is called a \emph{double EPW sextic}.
Double EPW sextics form a locally complete family of hyper-K\"ahler fourfolds of $\mathrm{K3}^{[2]}$-type with polarisation $h\coloneqq f^*\calO_Z(1)$ satisfying $h^4 = 12$ \cite[\S 1 and Thm.~1.1(2)]{OG-EPW}.
 The covering involution $\iota$ of $X$ is anti-symplectic, and its fixed locus $\Sigma_A\coloneqq f^{-1}(S_A)$ is a smooth surface mapped isomorphically onto $S_A$ \cite[Thm.~1.1 and \S 5]{OG-EPW}.

\subsection{Dual EPW sextics}\label{SS:dual}
Let $\Ap\subset\w^3V_6^\vee$ be the annihilator of $A$ for the natural pairing $\w^3V_6^\vee\otimes\w^3V_6\to\IC$. It is a Lagrangian subspace of $\w^3V_6^\vee$ for the wedge product, and the assignment $A\mapsto\Ap$ defines an isomorphism $\LG(\w^3V_6)\cong\LG(\w^3V_6^\vee)$. 

Following O'Grady~\cite{OG-dual} we set $\LG(\w^3V_6)_{00} \coloneqq  \{A\in\LG(\w^3V_6)_0 \ \vert\ \Ap\in\LG(\w^3V_6^\vee)_0\}$\,; this defines an open dense subset of $\LG(\w^3V_6)$.
Since $(\Ap)^\perp = A$, we have $A\in\LG(\w^3V_6)_{00}$ if and only if $\Ap\in\LG(\w^3V_6^\vee)_{00}$\,; in particular, for $A\in\LG(\w^3V_6)_{00}$ the facts recalled in \cref{SS:EPW} hold for $\Ap$ as well. For $A\in\LG(\w^3V_6)_{00}$, the two EPW sextics $Z\subset\IP(V_6)$ and $Z^\vee\subset\IP(V_6^\vee)$ associated with $A$ and $\Ap$ respectively are projectively dual to each other \cite[Prop.~3.1]{OG-EPW}\,; since $Z^\vee$ is a hypersurface, reflexivity \cite[Ch.~1]{Tevelev} implies that the Gauss map $Z\dashrightarrow Z^\vee$ is birational, see also \cite[\S 4.1]{OG-dual}.

\subsection{Gushel--Mukai fourfolds and their Lagrangian data}\label{SS:GMdata}
Let $V_5$ be a $5$-dimensional vector space. An \emph{(ordinary) Gushel--Mukai fourfold} is a smooth dimensionally transverse intersection
$$Y = \Gr(2,V_5)\cap\IP(W)\cap Q\subset\IP(\w^2V_5),$$
where $\IP(W)\subset\IP(\w^2V_5)$ is a hyperplane and $Q$ a quadric. The hyperplane $W$ is the kernel of a non-zero skew form $\omega_Y\in\w^2V_5^\vee$ on $V_5$, defined up to scalar.
We write $\calU_Y\subset V_5\otimes\calO_Y$ for the restriction to $Y$ of the tautological rank-$2$ subbundle on $\Gr(2,V_5)$, so that the fibre of $\calU_Y$ over $U_2\in Y$ is $U_2$\,; the bundle $\calU_Y$ is the \emph{Gushel bundle} of \cite{DK-class}.

Debarre and Kuznetsov \cite[Thm.~3.10 and Thm.~3.16]{DK-class} associate with $Y$  \emph{Lagrangian data} $(V_6(Y),V_5(Y),A(Y))$, 
where 
\begin{itemize}
\item $V_6(Y)\coloneqq H^0(\IP(W),\calI_Y(2))$ is the $6$-dimensional space of quadrics in $\IP(W)$ containing~$Y$ \cite[Thm.~2.3]{DK-class}, 
\item 
$V_5(Y)\subset V_6(Y)$ is the hyperplane of Pl\"ucker quadrics (those containing $\Gr(2,V_5)\cap\IP(W)$),   which is identified with $V_5$ up to scalar \cite[\S 2.1]{DK-linear}, 
\item $A(Y)\subset\w^3V_6(Y)$ is a Lagrangian subspace containing no decomposable vectors such that the line $A(Y)\cap\w^3V_5(Y)$ is spanned by $\omega_Y$ under the identification $\w^3V_5\cong\w^2V_5^\vee$ given by a volume form on $V_5$ \cite[Prop.~3.13(a)]{DK-class}.
\end{itemize}
Choosing an isomorphism $V_6(Y)\cong V_6$  embeds $V_5$ as a hyperplane of $V_6$, and sends $(V_6(Y),V_5(Y),A(Y))$ to Lagrangian data $(V_6,V_5,A)$, well defined up to the action of $\mathrm{GL}(V_6)$.
We then say that $Y$ has \emph{Lagrangian}~$A$, and that $X$ is the double EPW sextic \emph{associated with} $Y$.
Conversely, any Lagrangian data $(V_6,V_5,A)$ with $A$ containing no decomposable vectors and $\dim(A\cap\w^3V_5) = 1$ is the Lagrangian data of a Gushel--Mukai fourfold $Y_{V_5}\subset\Gr(2,V_5)$, unique up to isomorphism \cite[Thm.~3.10]{DK-class}.

\begin{defn}[Period partners and duals]\label{def:dual-GM}
    Two Gushel--Mukai fourfolds $Y_1$ and $Y_2$ with Lagrangian data $(V_6, V_5^1, A)$ and $(V_6, V_5^2, A)$ are called \emph{period partners}. 
    Two Gushel--Mukai fourfolds $Y$ and $Y^\vee$ are called \emph{dual} if their Lagrangian data are of the form $(V_6,V_5,A)$ and $(V_6^\vee,V_5',\Ap)$ respectively.
\end{defn}

For a hyperplane $V_5\subset V_6$ with $V_5^\perp$ spanned by $\xi$, the Lagrangian subspace $F_\xi = \xi\w(\w^2V_6^\vee)$ is the annihilator of $\w^3V_5$, so that $\dim(\Ap\cap F_\xi) = \dim(A\cap\w^3V_5)$.
Hence $\dim(A\cap\w^3V_5) = 1$ if and only if $[V_5^\perp]\in(Z^\vee)^1$, and dually $\dim(\Ap\cap\w^3V_1^\perp) = 1$ if and only if $[V_1]\in Z^1$\,; see also \cite[\S 2.2]{DK-linear}.
Thus the period partners of $Y$ are the Gushel--Mukai fourfolds $Y_{V_5^1}$ for $[V_5^{1\perp}]\in(Z^\vee)^1$, and the duals of $Y$ are the Gushel--Mukai fourfolds $Y^\vee_{V_1}$, with Lagrangian data $(V_6^\vee,V_1^\perp,\Ap)$, for $[V_1]\in Z^1$\,; in particular, the \emph{Plücker point} $[V_5^\perp]\in\IP(V_6^\vee)$ of $Y$ lies in $(Z^\vee)^1$ \cite[Prop.~3.13(c)]{DK-class}.

Debarre and Kuznetsov proved that period partners and duals of Gushel--Mukai fourfolds are all birational \cite[Thm.~4.15 and Thm.~4.20]{DK-class}.
We revisit their construction \cite[Prop.~4.13]{DK-class} of the birational map between two dual fourfolds in \cref{S:dual}.

\section{Dual Gushel--Mukai fourfolds}\label{S:dual}

We assume throughout this section  that $A\in\LG(\w^3V_6)_{00}$, so that $A$ and $\Ap$ contain no decomposable vectors and the Gushel--Mukai fourfolds with Lagrangian $A$ or $\Ap$ are smooth \cite[Thm.~3.16]{DK-class}. We let  $Y$ and $Y^\vee$ be dual Gushel--Mukai fourfolds with Lagrangian data $(V_6,V_5,A)$ and $(V_6^\vee,V_5',\Ap)$.
We set
$$V_1 \coloneqq  (V_5')^\perp\subset V_6, \qquad V_1' \coloneqq  V_5^\perp\subset V_6^\vee.$$
Recall that $[V_1']$ and $[V_1]$ are the Plücker points of $Y$ and of $Y^\vee$, and that we have $[V_1]\in Z^1$ and $[V_1']\in (Z^\vee)^1$.
The aim of this section is to review the birational map $Y\dashrightarrow Y^\vee$  constructed by Debarre and Kuznetsov 
and to show that it induces an isomorphism of transcendental motives $t(Y)\cong t(Y^\vee)$ as quadratic space objects.

\subsection{The two quadric fibrations}\label{SS:quadric}

We recall from \cite[\S 4]{DK-class} the two quadric fibrations of $Y$. 
The skew form $\omega_Y$ on $V_5$ of~\cref{SS:GMdata} has rank $4$, hence a one-dimensional kernel, which we denote by
$$v_0\coloneqq \ker_{V_5} \omega_Y. $$
In the notation of \cite[\S 4.2]{DK-class}, $\Sigma_1(Y)\subset\IP(V_5)$ is the union of the kernels of the non-zero skew forms in the line $A\cap\w^3V_5\subset\w^3V_5\cong\w^2V_5^\vee$\,; since this line is spanned by $\omega_Y$, we have $\Sigma_1(Y) = \{v_0\}$.

\begin{defn}[{\cite[\S 4.2]{DK-class}}]\label{def:1st-quadric}
    The \emph{first quadric fibration} is the map 
    $$\rho_1\colon\IP(\calU_Y)\to\IP(V_5) $$
    defined by sending an element $U_1\in\IP(U_2)$ in the fibre over $U_2\in Y$ to $U_1$.
\end{defn}
By \cite[Prop.~4.5]{DK-class} (see also \cite[Lem.~2.4]{DK-linear}), $\rho_1$ is a conic fibration away from $v_0$, and the conic $\rho_1^{-1}(v)$ is of corank $k$ if and only if $v\in Z^k$.\medskip

To describe the fibres of the second quadric fibration, we 
define 
$$\Sigma_2(Y)\coloneqq\{U_3\in \Gr(3, V_5)~|~U_3\text{ is isotropic for }\omega_Y\}. $$
Note that $v_0 \in U_3$ for any $U_3\in\Sigma_2(Y)$.
    Consider the following strata
    $$C_A^{\ge k}\coloneqq\{U_3\in\Gr(3, V_6)~|~\dim(A\cap(V_6\w(\w^2 U_3)))\ge k\}\quad \text{and} \quad C_A^k\coloneqq C_A^{\ge k}\setminus C_A^{\ge k+1}. $$
The top stratum $C^{\ge 1}_A$ is a quartic hypersurface and the stratum $C_A^{\ge 2}$ is a so-called EPW cube\,; see \cite{IKKR}.

\begin{defn}[{\cite[\S 4.4]{DK-class}}]\label{def:2nd-quadric}
    The \emph{second quadric fibration} is the map 
    $$\rho_2\colon\IP(V_5/\calU_Y)\to\Gr(3, V_5)$$
    defined by sending an element $U_3\in \IP(V_5/U_2)$ over $U_2\in Y$, considered as a three-dimensional subspace of $V_5$, to $U_3$. 
\end{defn}
Outside of $\Sigma_2(Y)$, the fibre of $\rho_2$ over $U_3$ is contained in the line $L_{U_3}\coloneqq\IP(W)\cap\Gr(2, U_3)$, and it is a quadric in $L_{U_3}$ of corank $k$ if and only if $U_3\in C_A^k$\,; over~$\Sigma_2(Y)$, $\rho_2$ is a conic fibration and the fibres are of corank $k-1$ if and only if $U_3\in C_A^k$ \cite[Prop.~4.10]{DK-class} (see also \cite[Lem.~2.5]{DK-linear}).

\subsection{The Debarre--Kuznetsov construction}\label{SS:DK}
Following \cite[\S 4.5]{DK-class}, we assume from now on, up to and including \cref{C:transc},
that
\begin{equation}\label{E:28}
V_1\subset V_5, \text{ or equivalently } V_1'\subset V_5',
\end{equation}
and that
\begin{equation}\label{E:30}
[V_1]\notin\Sigma_1(Y) = \{v_0\},
\end{equation}
which is condition (30) of \emph{loc.\ cit.}, namely $[V_1]\notin\Sigma_1(Y)\cup Z^{\ge 3}$, since $Z^{\ge 3}=\varnothing$.
The corresponding condition $[V_1']\notin\Sigma_1(Y^\vee)\cup (Z^\vee)^{\ge 3}$ for $Y^\vee$ holds automatically. 
Indeed, $(Z^\vee)^{\ge 3} = \varnothing$ since $\Ap\in\LG(\w^3V_6^\vee)_0$, and $[V_1']\in\Sigma_1(Y^\vee)$ if and only if $[V_1]\in\Sigma_1(Y)$, both conditions meaning that $A\cap(V_1\w(\w^2V_5))\neq 0$ \cite[Lem.~4.4 and Rem.~B.4]{DK-class}.
Thus the pair $(Y,Y^\vee)$ satisfies the hypotheses of \cite[Prop.~4.13]{DK-class}, which will be used below.

\subsubsection{The conic $c$}
Let $\Gr(1,V_5/V_1) \coloneqq  \{U_2\in\Gr(2,V_5) \ \vert\ V_1\subset U_2\} = \IP(V_1\w V_5)\cong\IP^3$. 
It follows from the description of the first quadric fibration in \cref{def:1st-quadric} and \cref{E:30} and $[V_1]\in Z^1$ that the intersection 
$$c \coloneqq  Y\cap\Gr(1,V_5/V_1) = Q\cap\IP(V_1\w V_1^{\perp\omega_Y})$$
is a conic of corank exactly one in the plane $\IP(V_1\w V_1^{\perp\omega_Y})$.
It is the union of two distinct lines
$$c = \ell_1\cup\ell_2, \qquad \ell_i = \IP(V_1\w T_i),$$
where $T_1, T_2$ are two distinct $3$-dimensional subspaces with $V_1\subset T_i\subset V_1^{\perp\omega_Y}$.
In the same way $c^\vee \coloneqq  Y^\vee\cap\Gr(1,V_5'/V_1') = \ell_1^\vee\cup\ell_2^\vee$ is a reduced singular conic.

\subsubsection{The birational map}
Consider the second quadric fibration $\rho_2\colon\IP(V_5/\calU_Y)\to\Gr(3, V_5)$ introduced in \cref{def:2nd-quadric}.
Restricting it to $\Gr(2, V_5/V_1)$, considered as a subset of $\Gr(3, V_5)$, yields the following diagram.
$$\xymatrix{ & \widetilde{Y}_0\ar[dl]_{\mu_0}\ar[dr]^{\tilde\rho_0} & \\ Y & & \Gr(2,V_5/V_1).}$$
The fibre of $\mu_0$ over $U_2\in Y$ is the point $U_2+V_1$ if $V_1\not\subset U_2$ and the plane $\IP(V_5/U_2)$ if $U_2\in c$. 
By \cite[Lem.~4.12]{DK-class}, $\mu_0$ is the blow-up of $Y$ along $c$, and $\widetilde{Y}_0$ is integral and normal.
The Stein factorisation of $\tilde\rho_0$ is
$$\widetilde{Y}_0\xrightarrow{g_0}\overline{Y}\xrightarrow{\pi}\Gr(2,V_5/V_1),$$
where $g_0$ is birational and $\pi$ is the double cover branched along the quartic threefold $C_A^{\ge 1}\cap\Gr(2,V_5/V_1)$, as can be seen from the proof of \cite[Prop.~4.13]{DK-class}. 
The variety $\overline{Y}$ is integral, and it is normal because it is the Stein factorisation of a morphism from the normal variety $\widetilde{Y}_0$.
We identify $\Gr(3,V_6)$ with $\Gr(3,V_6^\vee)$ via $U_3\mapsto U_3^\perp$. 
The annihilator of $V_6\w(\w^2U_3)$ is $V_6^\vee\w(\w^2U_3^\perp)$, so that $\dim(\Ap\cap(V_6^\vee\w(\w^2U_3^\perp))) = \dim(A\cap(V_6\w(\w^2U_3)))$, and hence $C_A^{\ge k} = C_{\Ap}^{\ge k}$ for all $k$\,; for $k=1$, this is \cite[Lem.~B.10]{DK-class}.
Since $\Gr(3,V_5)\cap\Gr(3,V_5') = \Gr(2,V_5/V_1)$ inside $\Gr(3,V_6) = \Gr(3,V_6^\vee)$ by \cref{E:28}, the same construction for $Y^\vee$ produces $\widetilde{Y}_0^\vee\to\overline{Y}^\vee\to\Gr(2,V_5/V_1)$ with the same branch divisor, and $\overline{Y}^\vee$ is normal as well. A double cover of a smooth variety with normal total space is determined by its branch divisor up to twisting by a $2$-torsion line bundle\,; since $\Pic(\Gr(2,V_5/V_1))\cong\IZ$ has no $2$-torsion, we get $\overline{Y}^\vee\cong\overline{Y}$ over $\Gr(2,V_5/V_1)$. We obtain the diagram
\begin{equation}\label{E:DKdiagram}
\xymatrix{
    \widetilde{Y}_0\ar[d]_{\mu_0}\ar[r]^{g_0}\ar[dr]^{\tilde{\rho}_0} & \overline{Y}\ar[d]^\pi & \widetilde{Y}_0^\vee\ar[d]^{\mu_0^\vee}\ar[l]_{g_0^\vee}\ar[dl]_{\tilde{\rho}_0^\vee} \\
    Y & \Gr(2, V_5/V_1)& Y^\vee
}
\end{equation}
in which all maps are birational except for $\pi$, $\tilde{\rho}_0$, and $\tilde{\rho}_0^\vee$, which have degree $2$. 
In particular, Debarre and Kuznetsov~\cite{DK-class} obtain a birational map
\begin{equation}\label{def:phi}
    \varphi\coloneqq \mu_0^\vee\circ (g_0^\vee)^{-1} \circ g_0 \circ \mu_0^{-1}\colon Y\dashrightarrow Y^\vee.
\end{equation}
As remarked in \cite[Rem.~4.14]{DK-class}, it can be seen from the description of the fibres of the second quadric fibration that the map $g_0$ contracts the lines of $Y$ meeting $c$ and the conics of~$Y$ meeting $c$ twice when $C_A^{\ge 4}=\varnothing$.
The former are parametrised by $C_A^{\ge 2}\cap\Gr(2, V_5/V_1)$ and the latter by $\Sigma_2(Y)\cap \Gr(2, V_5/V_1)$.
Since every $U_3\in\Sigma_2(Y)$ contains $v_0$, a $3$-dimensional subspace $U_3\supset V_1$ lies in $\Sigma_2(Y)$ if and only if $V_1+v_0\subset U_3\subset V_1^{\perp\omega_Y}$.
Since $V_1\neq v_0$ by \cref{E:30}, this locus is the line $\{U_3 \mid V_1+v_0\subset U_3\subset V_1^{\perp\omega_Y}\}\cong\IP^1$.

\subsection{The iterated blow-up and smallness}\label{SS:small}
The variety $\widetilde{Y}_0 = \Bl_cY$ is singular, as is shown below in \cref{L:localmodel}. 
We replace it by the iterated blow-up
$$\widetilde{Y} \coloneqq  \Bl_{\bar\ell_2}\Bl_{\ell_1}Y\stackrel{\mu}{\longrightarrow}Y$$
and prove that it admits a map to $\widetilde{Y}_0$, where $\bar\ell_2$ is the strict transform of $\ell_2$ in $\Bl_{\ell_1}Y$.
Both centres are smooth rational curves in smooth fourfolds, so $\widetilde{Y}$ is smooth.
Denote the strict transform of the exceptional divisor of $\Bl_{\ell_1}Y$ in $\widetilde{Y}$ by $E_1$ and the exceptional divisor of the second blow-up by $E_2$. 
When referring to $\widetilde{Y}^\vee$, we denote these by $E_1^\vee$ and $E_2^\vee$.

\begin{lem}\label{L:localmodel}
    Let $p\coloneqq \ell_1\cap \ell_2$ be the node of $c$.
    Then:
\begin{enumerate}[(i)]
\item The singular locus of $\widetilde{Y}_0 = \Bl_cY$ is a line $S\cong\IP^1$ contained in the plane $\mu_0^{-1}(p)\cong\IP(V_5/p)$.
\item There is a birational morphism $\nu\colon \widetilde{Y}\to\widetilde{Y}_0$ over $Y$, which is an isomorphism over $\widetilde{Y}_0\setminus S$ and whose fibres over the points of $S$ are $\IP^1$'s. The exceptional locus of $\nu$ is a smooth surface, the $\IP^1$-bundle $\nu^{-1}(S)\to S$.
\end{enumerate}
\end{lem}
\begin{proof}
Both assertions are local around the node $p$.
Near $p$ choose coordinates $x,y,z,w$ on~$Y$ centred at $p$ such that $\ell_1 = \{y=z=w=0\}$ and $\ell_2 = \{x=z=w=0\}$.
	The ideal of $c$ is $I_c = (z,w,xy)$, and $\Bl_cY$ is covered by the three affine charts on which the inverse image $I_c\cdot\calO_{\widetilde{Y}_0}$ is generated by $xy$, $z$ and $w$ respectively\,: the first is $\{z = a\,xy,\ w = b\,xy\}\cong\mathbb A^4_{x,y,a,b}$, the second is the hypersurface $\{xy = a z\}\subset\mathbb A^5_{x,y,z,a,b}$ (with $w = bz$), singular exactly along the line $\{x=y=z=a=0\}$, and the third is the hypersurface $\{xy = a w\}\subset\mathbb A^5_{x,y,w,a,b}$ (with $z = bw$, where now $a = xy/w$ and $b = z/w$), singular exactly along the line $\{x=y=w=a=0\}$.
The exceptional fibre $\mu_0^{-1}(p)$ is the plane $\IP^2$ with homogeneous coordinates the three generators $(z:w:xy)$, and the singular locus $S$ is the line $\{xy = 0\}$ in it. 
This proves (i).

For (ii), we use the universal property for blow-ups \cite[Prop.~II.7.14]{Hartshorne}. 
The blow-up $\Bl_{\ell_1}Y$ is covered by three charts. 
The strict transform $\bar\ell_2$ lies in the chart $\{z=yz_1,w=yw_1\}$, where it is the line $\{x=z_1=w_1=0\}$.
Thus $I_c\cdot \calO$ is invertible in the other two charts, while it is $y\cdot(x,z_1,w_1)$ in this chart.
Hence we obtain a morphism $\nu\colon\widetilde{Y}\to\widetilde{Y}_0$ over $Y$.
Over $\mu_0^{-1}(p)$, a direct comparison of the charts shows that the fibre $\mu^{-1}(p)$ is the union of a plane, namely the fibre of $E_2\to\bar\ell_2$ over the point $o \coloneqq  \bar\ell_2\cap E_1$, and of the surface $F_1 \coloneqq  E_1\cap\mu^{-1}(p)$, which is the blow-up at $o$ of the fibre of the first exceptional divisor over~$p$.
The two meet along the $(-1)$-curve of $F_1$. The map $\nu$ sends the plane isomorphically onto $\mu_0^{-1}(p)$ and contracts $F_1$ onto $S$ along its ruling, completing the proof.
\end{proof}

We set $g\coloneqq g_0\circ\nu\colon \widetilde{Y}\to\overline{Y}$ and $\tilde\rho \coloneqq  \pi\circ g\colon \widetilde{Y}\to\Gr(2,V_5/V_1)$, and similarly $g^\vee\colon \widetilde{Y}^\vee\to\overline{Y}$ for the dual. 
Recall from \cite[\S 2.1]{dCM} that a proper surjective morphism $f\colon M\to N$ of complex varieties is \emph{small} if $2\dim f^{-1}(y)<\dim N-\dim N^\delta_f$ for all $\delta>0$ and all $y\in N^\delta_f \coloneqq  \{y \ \vert\ \dim f^{-1}(y) = \delta\}$. A birational morphism between fourfolds is small if and only if all fibres have dimension $\le 1$ and the set of points with $1$-dimensional fibres has dimension~$\le 1$.

\begin{prop}\label{P:small}
Assume $C_A^{\ge 4} = \varnothing$ and
\begin{equation}\label{E:star}
\dim\big(C_A^{\ge 2}\cap\Gr(2,V_5/V_1)\big)\le 1.
\end{equation}
Then $g\colon \widetilde{Y}\to\overline{Y}$ is small. 
More precisely, $g$ contracts the $\IP^1$-bundle over the singular locus~$S$ of $\Bl_c Y$, the locus swept out by the lines meeting $c$, and the surface swept out by the conics meeting $c$ twice.
The same applies to $g^\vee$.
\end{prop}
\begin{proof}
Since $\pi$ is finite, a fibre of $g$ is a closed subset of a fibre of $\tilde\rho$, and it suffices to show that all fibres of $\tilde\rho$ have dimension $\le 1$ and that the set $D\subset\Gr(2,V_5/V_1)$ of points with $1$-dimensional fibres has dimension $\le 1$.

For $U_3\in\Gr(2,V_5/V_1)$, the fibre $\tilde\rho_0^{-1}(U_3)$ is identified by $\mu_0$ with the fibre $Y\cap\Gr(2,U_3)$ of $\rho_2$. By \cref{SS:quadric}, and since $C_A^{\ge 4}=\varnothing$, it is finite unless $U_3\in C_A^{\ge 2}$ or $U_3\in\Sigma_2(Y)$, in which case it is a line, resp.\ a conic.
By \cref{L:localmodel}, $\nu$ is an isomorphism away from $\nu^{-1}(S)$, whose fibres over $S$ are $\IP^1$'s, and $\tilde\rho_0$ is injective on $S$, since it is injective on the plane $\mu_0^{-1}(p)=\IP(V_5/p)\to\Gr(3,V_5)$.
Hence all fibres of $\tilde\rho$ have dimension $\le 1$, and
$$D=\big(C_A^{\ge 2}\cap\Gr(2,V_5/V_1)\big)\cup\big(\Sigma_2(Y)\cap\Gr(2,V_5/V_1)\big)\cup\tilde\rho_0(S).$$
The first piece has dimension $\le 1$ by \cref{E:star}, the second is a line by the end of \cref{SS:DK}, and the third is a line since $S\cong\IP^1$.
Over these three loci, of dimension at most $1$, $g$ contracts the locus swept out by the lines meeting $c$, the surface swept out by the conics meeting $c$ twice, and the $\IP^1$-bundle~$\nu^{-1}(S)$, respectively.
The same argument applied to $g^\vee$ completes the proof.
\end{proof}

\subsection{The motives of $\widetilde{Y}$ and $\widetilde{Y}^\vee$}\label{SS:dCM}
We now assume that $C_A^{\ge 4}=\varnothing$ and that $g\colon \widetilde{Y}\to\overline{Y}$ and $g^\vee\colon \widetilde{Y}^\vee\to\overline{Y}$ are both small\,; by \cref{P:generic}, this is the case for a general choice of $(V_1,V_5)$ with $V_1\subset V_5$.
Let $\tilde{\varphi}\colon \widetilde{Y}\dashrightarrow\widetilde{Y}^\vee$ 
be the birational map $(g^\vee)^{-1}\circ g$, let $\overline{Y}^\circ\subset\overline{Y}$ be the dense open subset over which both $g$ and $g^\vee$ are isomorphisms, and let
$$\Gamma\subset\widetilde{Y}\times\widetilde{Y}^\vee$$
be the closure of the graph of $\tilde{\varphi}$, that is, the unique irreducible component of $\widetilde{Y}\times_{\overline{Y}}\widetilde{Y}^\vee$ dominating~$\overline{Y}$. We view $\Gamma\in\CH_4(\widetilde{Y}\times\widetilde{Y}^\vee)$ as a correspondence $\Gamma\colon \h(\widetilde{Y})\to\h(\widetilde{Y}^\vee)$.

\begin{thm}\label{T:dCM}
The correspondence $\Gamma$ induces an isomorphism of Chow motives $\h(\widetilde{Y})\stackrel{\sim}{\longrightarrow}\h(\widetilde{Y}^\vee)$ whose inverse is its transpose ${}^t\Gamma$.
\end{thm}
\begin{proof}
    This is \cite[Rem.~2.4.2]{dCM}.
    Since $g$ and $g^\vee$ are small, $\Gamma$ is the unique irreducible component of $\widetilde{Y}\times_{\overline{Y}}\widetilde{Y}^\vee$ of dimension~$4$, while $\Delta_{\widetilde{Y}}$ is the unique irreducible component of $\widetilde{Y}\times_{\overline{Y}}\widetilde{Y}$ of dimension~$4$, so ${}^t\Gamma\circ\Gamma=\lambda\Delta_{\widetilde{Y}}$ as correspondences over $\overline{Y}$ \cite[Def.~2.3.1]{dCM}.
    Restricting to the open $\overline{Y}^\circ$ shows $\lambda=1$ and hence ${}^t\Gamma\circ\Gamma=\Delta_{\widetilde{Y}}$ as correspondences (not over $\overline{Y}$) \cite[Rem.~2.3.4(d)]{dCM}.
    The argument showing $\Gamma\circ{}^t\Gamma=\Delta_{\widetilde{Y}^\vee}$ is analogous.
\end{proof}

\subsection{The transcendental motives of $Y$ and $Y^\vee$}
Let $\mu\colon \widetilde{Y}\to Y$ and $\mu^\vee\colon \widetilde{Y}^\vee\to Y^\vee$ be the blow-down maps. Since $\mu$ is the composition of two blow-ups of smooth fourfolds along smooth rational curves, the blow-up formula  gives an isomorphism of Chow motives
\begin{equation}\label{E:blowup}
\h(\widetilde{Y})\cong\h(Y)\oplus\big(\unit(-1)\oplus\unit(-2)\big)^{\oplus 2}\oplus\big(\unit(-2)\oplus\unit(-3)\big)^{\oplus 2},
\end{equation}
in which the first summand is embedded by $\mu^\ast\colon \h(Y)\to\h(\widetilde{Y})$, with $\mu_*\mu^* = \mathrm{id}$.

By \cite[Prop.~4.2]{FuMoonen}, the cycle class map identifies $\CH^i(Y)$ with $\IQ$ for $i = 0,1,4$ and with the space $ H^4(Y,\IQ)_\Hdg$ of Hodge classes for $i = 2$\,; in particular,
\begin{equation}\label{E:CHhomGM}
\CH^i(Y)_\hom = 0\ \mbox{ for } i\neq 3, \qquad\mbox{so that}\qquad \CH_*(Y)_\hom = \CH_1(Y)_\hom.
\end{equation}
Choose an orthogonal basis $a_1,\ldots,a_r$ of $\CH^2(Y)$ for the intersection form (which is non-degenerate on Hodge classes). The correspondences $\pi^0 \coloneqq  [x\times Y]$, $\pi^2 \coloneqq  \frac1{10}[h^3\times h]$, $\pi^6 \coloneqq  \frac1{10}[h\times h^3]$, $\pi^8 \coloneqq  [Y\times x]$ and $\pi^4_\alg \coloneqq  \sum_i\frac1{\deg(a_i^2)}[a_i\times a_i]$ are mutually orthogonal idempotents, and so is $\pi_\tr \coloneqq  \Delta_Y-\pi^0-\pi^2-\pi^4_\alg-\pi^6-\pi^8$. This yields a decomposition
\begin{equation}\label{E:CKGM}
\h(Y) \cong\unit\oplus\unit(-1)\oplus\unit(-2)^{\oplus r}\oplus t(Y)\oplus\unit(-3)\oplus\unit(-4), \qquad t(Y) \coloneqq  (Y,\pi_\tr,0),
\end{equation}
where $t(Y)$ is the \emph{transcendental motive} of $Y$\,; see also \cite[\S 7.3--7.4]{FuMoonen}. 
Its cohomology is the transcendental part $ H^4(Y,\IQ)_\tr$, and its Chow groups satisfy
\begin{equation}\label{E:CHt}
\CH_*(t(Y)) = \CH_1(Y)_\hom.
\end{equation}
Note that $\pi_\tr$ is a symmetric correspondence. Consequently $t(Y)$ is an orthogonal direct summand of $\h(Y)$ for the intersection pairing, and we regard it as a \emph{quadratic space object} in the sense of Fu and Vial \cite[\S 2.3]{FuVial}.
Concretely, by \cite[Prop.~2.1]{FuVial},  for two Gushel--Mukai fourfolds $Y_1$ and $Y_2$, an isomorphism $f\colon t(Y_1)\to t(Y_2)$ of Chow motives is an isomorphism as quadratic space objects if and only if the inverse of $f$ is its transpose ${}^tf$. 

\begin{cor}\label{C:transc}
    Let $Y$ and $Y^\vee$ be dual Gushel--Mukai fourfolds that satisfy the conditions of \cref{P:small}.
    Then
    $$\Theta\coloneqq \pi_\tr^{Y^\vee}\circ\mu^\vee_\ast\circ\Gamma\circ\mu^\ast\circ\pi_\tr^{Y}\colon\, t(Y)\to t(Y^\vee) $$
    is an isomorphism of quadratic space objects.
    Moreover, $\Theta_\ast= \varphi_\ast\colon \chow_1(Y)_\hom \stackrel{\sim}{\rightarrow} \chow_1(Y^\vee)_\hom$.
\end{cor}
\begin{proof}
    By \cref{T:dCM}, the correspondence $\Gamma$ is an isomorphism with $\Gamma^{-1}={}^t\Gamma$.
    We show that $\Theta^{-1}={}^t\Theta$.
    Let $j$ be the composition $t(Y)\to\h(Y)\to\h(\widetilde{Y})$, so ${}^tj=\pi_\tr^Y\mu_\ast$ and ${}^tj\,j=\id$.
    Define $j^\vee\colon t(Y^\vee)\to\h(\widetilde{Y}^\vee)$ analogously.
    Then 
    \begin{align*}
        \Theta\,{}^t\Theta &= {}^tj^\vee\,\Gamma j\,{}^tj\,{}^t\Gamma j^\vee\\
        &= {}^tj^\vee\,\Gamma\,{}^t\Gamma j^\vee- {}^tj^\vee\,\Gamma(\id_{\h(\widetilde{Y})}-j\,{}^tj)\,{}^t\Gamma j^\vee\\
        &=\id_{t(Y^\vee)}- {}^tj^\vee\,\Gamma(\id_{\h(\widetilde{Y})}-j\,{}^tj)\,{}^t\Gamma j^\vee.
    \end{align*}
   Now $\id_{\h(\widetilde{Y})}-j\,{}^tj=(\id-\mu^\ast\mu_\ast)+\mu^\ast(\id-\pi_\tr^Y)\mu_\ast$, where the first term is a projector onto the complement of $\mu^\ast\h(Y)$ in $\h(\widetilde{Y})$, which is a direct sum of Lefschetz motives, and where the second term is the projector onto the Lefschetz summands of $\mu^\ast\h(Y)$.
    From \cref{E:CHt} and the symmetry of $\pi_\tr$, we have
$$
    \Hom(\unit(-j),t(Y)) = \CH^j(t(Y)) = 0  \mbox{ for } j\neq 3,~\Hom(t(Y),\unit(-j)) = \CH^{4-j}(t(Y)) = 0  \mbox{ for } j\neq 1,
$$
    so   
    that any morphism $t(Y^\vee)\to t(Y^\vee)$ factoring through Lefschetz motives vanishes, and hence that $\Theta\,{}^t\Theta=\id_{t(Y^\vee)}$.
    An analogous argument shows ${}^t\Theta\,\Theta=\id_{t(Y)}$.
    Finally, the action of $\Theta$ on $\chow_1(Y)_\hom$ is the one induced by the correspondence obtained by taking the closure of the graph of the birational map $\varphi$, \emph{i.e.}, it agrees with $\varphi_\ast$.
\end{proof}

\begin{rmk}\label{R:FuMoonen}
    Fu and Moonen \cite[Thm.~8.2]{FuMoonen}  prove that two dual Gushel--Mukai fourfolds have $\h^4(Y)\cong\h^4(Y^\vee)$ using the equivalence of the Kuznetsov components of $Y$ and $Y^\vee$ established in~\cite{KP-cones}.
  When $Y$ and $Y^\vee$ satisfy the conditions of \cref{P:small}, \cref{C:transc} shows that the birational map $Y\dashrightarrow Y^\vee$ of \cref{SS:DK} induces an isomorphism $t(Y)\cong t(Y^\vee)$ with the following two further features\,: the induced isomorphism is an isomorphism of quadratic space objects, and the explicit geometry of the birational map is what we use in~\cref{S:motives} to prove \cref{T:FH-intro}.
\end{rmk}

The condition~\cref{E:28} that $Y$ and $Y^\vee$ satisfy $V_1\subset V_5$ is not an open condition on the pair $(Y,Y^\vee)$ and hence the arguments of this section do not apply to a general pair.
The next corollary will not be used in the rest of the paper, but extends \cref{C:transc} to general pairs of dual Gushel--Mukai fourfolds.
\begin{cor}\label{C:partners}
    Let $A$ be a general Lagrangian. 
    For any two dual Gushel--Mukai fourfolds, resp.\ period partners, $Y_1$ and $Y_2$, each lying outside a finite set depending only on $A$, there exists an isomorphism
    $$t(Y_1)\stackrel{\sim}{\longrightarrow} t(Y_2) $$
    as quadratic space objects.
\end{cor}
\begin{proof}
    We show that outside a finite set all period partner Gushel--Mukai fourfolds 
    can be connected by pairs satisfying the conditions of \cref{P:small}. 
    It follows from \cref{C:commondual}(ii) that only those $Y$ defined by Lagrangian data $(V_6, V_5, A)$ need to be excluded for which $Z_{V_5}\subset B_A$, where $Z_{V_5}\coloneqq Z\cap\IP(V_5)$ and $B_A\subset Z$ is the union of the lines of $\IP(V_6)$ contained in $Z$.
    Since $\dim B_A\le 3$ by \cref{L:notuniruled}, only finitely many Gushel--Mukai fourfolds need to be excluded. 
    Since both \cref{C:commondual} and \cref{L:notuniruled} apply to $A^\perp$ as well, the same is true for dual Gushel--Mukai fourfolds.

    \cref{C:commondual} shows that for any two period partners $Y_1$ and $Y_2$ outside the finite set of excluded Gushel--Mukai fourfolds there is a third period partner $Y_3$, such that each pair $(Y_1,Y_3)$ and $(Y_2,Y_3)$ admits a common dual $Y^\vee_1$ and $Y^\vee_2$, such that $(Y_1,Y^\vee_1), (Y_3,Y^\vee_1), (Y_3,Y^\vee_2), (Y_2,Y^\vee_2)$ satisfy the conditions of \cref{P:small}.
    \cref{C:transc} then provides  for each such pair an isomorphism $\Theta$ as quadratic space objects.
    Composing them and their inverses yields the result. 

    For two dual Gushel--Mukai fourfolds $Y$ and $Y^\vee$, neither of which is among the excluded ones, it is possible to find a period partner $Y_1$ of $Y$ such that $(Y_1,Y^\vee)$ satisfies the conditions of \cref{P:small} by \cref{C:commondual}(iii) applied to $Y^\vee$.
    By \cref{C:transc}, this yields an isomorphism $t(Y_1)\cong t(Y^\vee)$ of quadratic space objects.
    Composing it with the isomorphism $t(Y)\cong t(Y_1)$ constructed in the previous paragraph concludes the proof.
\end{proof}

\section{The surfaces $X_{V_4}$ and  $F_H$}\label{S:FH}

Let $X$ be a double EPW sextic and $V_4\subset V_6$ be a $4$-dimensional subspace.
Consider the double hyperplane section 
$$X_{V_4}\coloneqq f^{-1}(\IP(V_4))\subset X. $$
For general $X$ and $V_4$, the double hyperplane section $X_{V_4}$ is isomorphic to a surface $F_H$ obtained as a surface of lines in a Gushel--Mukai fourfold. 
In \cref{S:motives} we exploit this geometric description to prove \cref{T:FH-intro} for $F_H$, before extending the result to any smooth double hyperplane section $X_{V_4}$.
The aim of this section is to describe the geometry of the surfaces~$F_H$.

\subsection{Lines in Gushel--Mukai fourfolds}\label{SS:FHdef}
Let $Y$ be a Gushel--Mukai fourfold.
    A line $\ell$ in $\Gr(2, V_5)$ is of the form $\IP(U_1\w U_3)$ for a flag $U_1\subset U_3\subset V_5$.
    The line~$U_1$ is called the \emph{pivot} of $\ell$ and the 3-dimensional space $U_3$ is called the \emph{carrier} of $\ell$. 
    Let $F_1(Y)$ be the Fano variety of lines in $Y$ and define the \emph{pivot map} as
    $$\sigma\colon F_1(Y)\to\IP(V_5),\quad \ell=(U_1,U_3)\mapsto U_1. $$
Debarre and Kuznetsov~\cite[Thm.~4.7(c)]{DK-linear} prove that the pivot map has image inside $Z_{V_5}=Z\cap \IP(V_5)$ and that it lifts to a birational morphism $\tilde{\sigma}\colon F_1(Y)\to X_{V_5}$, where $X_{V_5}$ is the preimage of $Z_{V_5}$ under the double cover $X\to Z$. 
The morphism $\tilde\sigma$ is an isomorphism over the complement of the two points of $f^{-1}(v_0)$ as soon as $[V_5^\perp]\notin (S_A)^\vee$ by \cite[Cor.~5.2]{DK-linear}.

Via~$\tilde\sigma$, the involution~$\iota$ induces a birational involution of~$F_1(Y)$, still denoted~$\iota$, which admits the following geometric description on the open subset of lines whose pivot is not~$v_0$. 
Consider a line $\ell=(U_1, U_3)$, whose pivot is not $v_0$. 
Then, since $\ell\subset Y\subset \IP(W)$, $\omega_Y$ is zero on $U_1\w U_3$, \emph{i.e.}, $\ell$ is a line in $\IP(U_1\w U_1^{\perp \omega_Y})\cong \IP^2$.
Since $\ell\subset Y\subset Q$, we have $\ell\subset\IP(U_1\w U_1^{\perp \omega_Y})\cap Q$, which is the conic $\rho_1^{-1}(U_1)$, where $\rho_1$ is the first quadric fibration from \cref{def:1st-quadric}. 
Then, the involution switches the two lines contained in this degenerate conic, since these are the lines with pivot $U_1$ \cite[Prop.~4.1]{DK-linear}, which $\tilde\sigma$ maps to the points of $f^{-1}(U_1)$. 

\begin{defn}
    Let $H=\IP(V_4)\subset \IP(V_5)$ be a hyperplane. We write
    $$ F_H\coloneqq \sigma^{-1}(H)\subset F_1(Y)$$ for
    the scheme of lines in $Y$ whose pivot lies in $H$.
\end{defn}
We also define
$$\Delta_H\coloneqq Z\cap \IP(V_4) \qquad\mbox{and}\qquad Y_H\coloneqq \rho_1^{-1}(H)\subset\IP(\calU_Y).$$
Since the singular locus of $Z$ is of degree $40$, Bertini's Theorem shows that for general~$H$,
$\Delta_H$ is an irreducible sextic surface whose singular locus consists of the $40$ points of $S_A\cap\IP(V_4)$  at which $\IP(V_4)$ meets the surface $S_A$ of degree $40$ transversally\,; these are ordinary double points, since along $S_A$ the germ of $Z$ is the product of a smooth surface germ with an $A_1$-surface singularity \cite[Prop.~2.8]{OG-EPW}.

The varieties $F_H$, $\Delta_H$, and $Y_H$ were introduced and studied in a more general context in \cite{BFKKMMT}.
We collect below the results we need\,; in particular, for $H$ general, $F_H$ is
a smooth surface isomorphic to a double hyperplane section in $X$, and $\rho_1\colon Y_H \to H$ is a
conic bundle.

\begin{prop}[{\cite{DK-linear, BFKKMMT}}]\label{P:FH}
Let $Y$ be a general Gushel--Mukai fourfold and let $H = \IP(V_4)$ be a general hyperplane of $\IP(V_5)$.
\begin{enumerate}[(i)]
	\item $Y_H\to H$ is a flat conic bundle with discriminant divisor $\Delta_H$. The surface parametrising the lines contained in the fibres of $Y_H\to H$ is $\FH$, and the projection $Y_H\to Y$ is the blow-up of $Y$ along the smooth quartic del Pezzo surface $S_{V_4} \coloneqq  Y\cap\Gr(2,V_4)$.
	
    \item The lift $\tilde\sigma\colon F_1(Y)\to X_{V_5}$ of the pivot map restricts to an isomorphism $\FH\stackrel{\sim}{\longrightarrow}X_{V_4} \coloneqq  f^{-1}(\Delta_H)$, which realises $F_H$ as the double cover of $\Delta_H$ branched along its $40$ nodes. In particular $\FH$ is a smooth surface, and the embedding $j\colon \FH\hookrightarrow X$ realises $F_H$ as a double hyperplane section\,; hence, $F_H$ is irreducible and $H_1(F_H,\IZ)=0$.
    
    \item The surface $\FH$ is stable under $\iota$, and $\iota|_{\FH}$ is the involution of the double cover $\FH\to\Delta_H$\,; it sends a line $\ell = \IP(v\w T)$ with pivot $v\in H$ to the other component of the conic $\rho_1^{-1}(v)$.

    \item $ H^2(\FH,\IQ)^-$ is a Hodge structure of K3 type of rank $28$, Hodge-isometric (up to the factor $-2$) via the universal line with $ H^4(Y_H,\IQ)_\prim$.
\end{enumerate}
\end{prop}
\begin{proof}
    (i) Flatness follows from \cite[\S 2.3 and Lem.~2.4]{DK-linear}, while the fact that the lines in the fibres are parametrised by $F_H$ is \cite[Prop.~4.1]{DK-linear}; see also \cite[\S 4.1]{BFKKMMT}. That $Y_H\to Y$ is the blow-up of $Y$ along the smooth quartic del Pezzo surface $S_{V_4}$ is \cite[\S 4.1]{BFKKMMT}.

    (ii) This is also \cite[Prop.~21]{BFKKMMT}, which follows from \cite[Cor.~5.2]{DK-linear}.
    Since $F_H$ is a double hyperplane section, it is simply connected by the Lefschetz hyperplane theorem, and hence it is irreducible and has $H_1(F_H,\IZ)=0$.

    (iii) The surface $F_H\cong X_{V_4}$ is $\iota$-stable and its quotient is $\Delta_H$\,; the description of $\iota|_{F_H}$ is the one given in \cref{SS:FHdef}, which applies since $v_0\notin H$.

    (iv) This is \cite[Prop.~20]{BFKKMMT}. 
    The stated $h^{1,1}=25$ in \emph{loc.\ cit.}\ is a typo and should read $h^{1,1}=26$.
\end{proof}

\subsection{Conics on the dual Gushel--Mukai fourfold}\label{SS:conics}
Throughout this subsection we consider a Gushel--Mukai fourfold $Y$ and a dual $Y^\vee$ of~$Y$, and we assume that $Y^\vee$ contains no plane.
For general $Y^\vee$, Iliev and Manivel~\cite{IM} relate the Hilbert scheme $F(Y^\vee)$ of conics of $Y^\vee$ to the double EPW sextic associated with $A$, that is to $X$.
Debarre and Kuznetsov~\cite{DK24} study Hilbert schemes of quadrics of any dimension on Gushel--Mukai varieties of any dimension, including degenerate situations.
In \cite[Thm.~7.12]{DK24} they extend the description of Iliev and Manivel to every smooth ordinary Gushel--Mukai fourfold\,; in particular, they show that the Iliev--Manivel description applies as soon as $Y^\vee$ contains no plane and $X$ is smooth\,; both hold here, the latter since $Z^{\ge 3}=\varnothing$.
In particular, all results of Iliev and Manivel cited below apply in this situation.

Let us recall the construction of Iliev and Manivel, in the notation of \cref{SS:quadric}, applied to $Y^\vee$. 
We write $Y^\vee=\Gr(2,V_5')\cap\IP(W')\cap Q'$ with Lagrangian data $(V_6^\vee,V_5',\Ap)$. 
There are three types of conics on~$Y^\vee$:
\begin{enumerate}
    \item $\tau$-conics are those whose spanned plane $\langle c\rangle$ is not contained in $\Gr(2, V_5')$.
    \item $\sigma$-conics are those whose spanned plane $\langle c \rangle$ is of the form $\IP(U_1\w U_4)\subset\Gr(2, V_5')$ for $U_4\subset U_1^{\perp \omega_{Y^\vee}}$.
    \item $\rho$-conics are those whose spanned plane $\langle c \rangle$ is of the form $\IP(\w^2 U_3)\subset\Gr(2, V_5')$ for some $U_3$ that is isotropic with respect to $\omega_{Y^\vee}$.
\end{enumerate}
The general conic in $Y^\vee$ is a $\tau$-conic.
Any $\tau$- or $\sigma$-conic $c$ defines a unique four-dimensional subspace $M_4\subset V_5'$ obtained by taking the span of all two-dimensional subspaces corresponding to points on $c$. 
Hence, any such conic is contained in a unique surface
$$S_{M_4}\coloneqq \Gr(2, M_4)\cap Y^\vee=\Gr(2, M_4)\cap Q'\cap \IP(W'). $$
This surface is the intersection of the two quadrics 
$$P_{M_4}\coloneqq \Gr(2, M_4)\cap (\IP(\w^2 M_4)\cap\IP(W')) \quad \text{and} \quad Q'|_{M_4}= Q'\cap (\IP(\w^2 M_4)\cap\IP(W'))$$
in $\IP(\w^2 M_4)\cap\IP(W')\cong\IP^4$.
The space $V_6(Y^\vee)\cong V_6^\vee$ of quadrics of $\IP(W')$ containing~$Y^\vee$ maps to the space of quadrics on $\IP(\w^2 M_4)\cap\IP(W')$ by restriction, thus defining a map
$$V_6^\vee\to \Sym^2(W'\cap\w^2 M_4)^\vee. $$
The kernel is  $M_4$, while the image is the pencil $\langle P_{M_4},Q'|_{M_4}\rangle $ consisting of the quadrics containing $S_{M_4}$, which are parametrised by hyperplanes $M_5\subset V_6^\vee$ containing $M_4$.
Since $Y^\vee$ contains no plane, the plane $\langle c\rangle$ spanned by the conic $c$ is contained in a unique member $Q_{M_5(c)}$ of the pencil.
Iliev and Manivel \cite{IM} show that 
$$\beta(c)\coloneqq [M_5(c)^\perp]\in\IP(M_4^\perp)\subset\IP(V_6) $$ 
lies on the EPW sextic $Z$.
The map $c\mapsto\beta(c)$ extends to a morphism $\beta\colon F(Y^\vee)\to Z$, which sends all $\sigma$- and $\rho$-conics to the Plücker point $[V_1]$ of $Y^\vee$, and $\beta$ factors through a morphism $\alpha\colon F(Y^\vee)\to X$ \cite[Lem.~4.12 and Prop.~4.18]{IM}\,; both statements hold as soon as $Y^\vee$ contains no plane \cite[Thm.~7.12]{DK24}. Since $F(Y^\vee)$ is irreducible \cite[Thm.~7.12]{DK24} and $f\circ\iota = f$, the morphism $\alpha$ is determined by $\beta$ only up to composition with~$\iota$\,; we fix this choice in~\eqref{E:normalization} below.

In fact, the morphism~$\alpha$ can be described more geometrically \cite[Prop.~4.9 and Lem.~4.12]{IM}, see also \cite[\S 3.4]{Zhang}. 
For $y\in Z\setminus (S_A\cup \{[V_1]\})$ the quadrics $Q_{M_5(c)}$ with $c\in\beta^{-1}(y)$ are of rank $4$ and carry two pencils of planes. 
Intersecting these with $Y^\vee$ yields conics.
The involution $\iota$ interchanges the two resulting families of conics.
Over $S_A$, the branch locus of~$f$, the quadrics are of rank $3$ and the two pencils coincide. 
The fibres over the Plücker point $[V_1]\in Z$ are the loci of $\sigma$- and of $\rho$-conics, which are each sent to the two different preimages of $[V_1]$ in $X$.

\subsection{Lines and conics on dual Gushel--Mukai fourfolds}

Let $Y$ and $Y^\vee$ be two dual Gushel--Mukai fourfolds satisfying \cref{E:28} and \cref{E:30} and the assumptions of \cref{P:small}.
In that case, we have the birational map $\tilde\varphi\colon \widetilde{Y}\dashrightarrow\widetilde{Y}^\vee$ of \cref{SS:dCM}, which is an isomorphism in codimension $1$ and lifts the birational map $\varphi\colon Y\dashrightarrow Y^\vee$ of~\cref{def:phi}.
In this subsection we prove that $\varphi$ sends a general line in $Y$ to a conic in $Y^\vee$, thereby inducing a rational map $F_1(Y)\dashrightarrow F(Y^\vee)$.
Assuming that $Y^\vee$ contains no plane, the Iliev--Manivel construction applies and composing with $\alpha\colon F(Y^\vee)\to X$ yields a rational map $F_1(Y)\dashrightarrow X$. We aim to prove this rational map $F_1(Y)\dashrightarrow X$ coincides with $\tilde{\sigma}$ or $\iota\circ\tilde{\sigma}$ on a dense open set\,; see \cref{P:normalize}.

Let us say something about the assumptions necessary for the arguments in this section. 
Apart from the conditions \cref{E:28}, \cref{E:30}, those of \cref{P:small}, and $Y^\vee$ not containing a plane, we require further general conditions on both $Y$ and $Y^\vee$ for the geometric arguments in this section to be valid.
We list them and where they are used in \cref{tab:generality}.
Since \cref{E:28} is a closed condition on pairs $(Y,Y^\vee)$, it is a priori not clear that all these conditions can be made to hold simultaneously. 
We prove that this is indeed possible in \cref{A:generality}.

We begin in \cref{SS:Weil} by studying the action of $\tilde\varphi$ on divisors. We use this to compute the degree of the strict transform of a general line in \cref{SS:image}.
We then show in \cref{SS:twoconics} that the involution commutes with the rational map $F_1(Y)\dashrightarrow X$ , and finally we show in \cref{SS:deck} that the rational map agrees with $\tilde{\sigma}$ or $\iota\circ\tilde{\sigma}$.

\subsubsection{Weil divisors on $\overline{Y}$}\label{SS:Weil}
The fourfold $\overline{Y}$ is normal and $g$, $g^\vee$ are small, so push-forward of Weil divisors identifies the class groups via
$$ g_\ast\colon\Pic(\widetilde{Y})\xrightarrow{\sim}\Cl(\overline{Y})\quad \text{and} \quad g^\vee_\ast\colon\Pic(\widetilde{Y}^\vee)\xrightarrow{\sim}\Cl(\overline{Y}),$$
whose inverse maps are given by strict transforms. 
Since $\Pic(Y) = \IZ h$, we have $\Pic(\widetilde{Y}) = \IZ h\oplus\IZ E_1\oplus\IZ E_2$, where we still write $h$ for $\mu^*h$, and similarly $\Pic(\widetilde{Y}^\vee) = \IZ h^\vee\oplus\IZ E_1^\vee\oplus\IZ E_2^\vee$. 
Since $g$ and $g^\vee$ are small, the birational map $\tilde\varphi\colon\widetilde{Y}\dashrightarrow\widetilde{Y}^\vee$ of \cref{SS:dCM} is an isomorphism in codimension~$1$, and hence induces an isomorphism $\tilde\varphi^*\colon \Pic(\widetilde{Y}^\vee)\to\Pic(\widetilde{Y})$, namely $g_*^{-1}\circ g^\vee_*$, which sends the class of a prime divisor to the class of its strict transform. 

The covering involution $\tau$ of the double cover $\pi\colon \overline{Y}\to\Gr(2,V_5/V_1)$ acts on $\Cl(\overline{Y})$, hence on $\Pic(\widetilde{Y})$ and $\Pic(\widetilde{Y}^\vee)$, compatibly with $\tilde\varphi^*$.
We denote all these actions by~$\tau^\ast$.
Let $\bar h \coloneqq  g^*\pi^*\sigma_1\in\Pic(\widetilde{Y})$ be the pullback of the hyperplane class of $\Gr(2,V_5/V_1)$, and $\bar h^\vee$ its analogue on $\widetilde{Y}^\vee$\,; thus $\tilde\varphi^*\bar h^\vee = \bar h$ and $\tau^*\bar h = \bar h$.

\begin{lem}\label{L:hbar}
	The following identities hold in $\Pic(\widetilde{Y})$\,:
$$\bar h = h-E_1-E_2, \qquad
 \tau^*E_i = \bar h-E_i, \qquad
\tau^*h = 3h-4E_1-4E_2.$$
\end{lem}
\begin{proof}
The map $Y\setminus c\to\Gr(2,V_5/V_1),~U_2\mapsto U_2+V_1$, is the restriction of the linear projection $\IP(\w^2V_5)\dashrightarrow\IP(\w^2(V_5/V_1))$ with centre $\IP(V_1\w V_5)$, whose intersection with $Y$ is $c$. Hence $\tilde\rho^*\calO(1) = \mu^*\calO_Y(1)\otimes\calI_c\cdot\calO_{\widetilde{Y}}$, and by the proof of \cref{L:localmodel} the pullback of the ideal of $c$ to $\widetilde{Y}$ is $\calO(-E_1-E_2)$.
This gives the first formula.

For the second formula, let $\bar D_i \coloneqq  g(E_i)\subset\overline{Y}$ and $\Sigma_i \coloneqq  \pi(\bar D_i)\subset\Gr(2,V_5/V_1)$. The fibre of $E_i\to\ell_i$ over $U_2\in\ell_i$ is mapped by $\tilde\rho$ onto the plane $\{U_3\supset U_2\}$, so $\Sigma_i = \{U_3\supset V_1 \ \vert\ \dim(U_3\cap T_i)\ge 2\}$ is a Schubert divisor of class $\sigma_1$.
Here, the $T_i$ are the carriers of the lines $\ell_i$.
A general $U_3\in\Sigma_i$ contains a unique $U_2\in\ell_i$, so $E_i\to\Sigma_i$ is birational, and so is $\bar D_i\to\Sigma_i$. 
Hence $\pi^*\Sigma_i = \bar D_i+\tau(\bar D_i)$ as Weil divisors, unless $\tau(\bar D_i) = \bar D_i$ and $\pi^*\Sigma_i = 2\bar D_i$. 
This would imply $\bar{h}=2E_i$, which is a contradiction to $\bar{h}=h-E_1-E_2$.
Hence $\bar{h}=E_i+\tau^\ast E_i$ and using the first two formulas, we obtain $\tau^\ast h=3h-4E_1-4E_2$.
\end{proof}

\begin{lem}\label{L:phi}
    Up to exchanging $E_1^\vee$ and $E_2^\vee$, we have for $\{i,j\}=\{1,2\}$\,:
    $$ \tilde{\varphi}^\ast E_1^\vee=E_i,\quad \tilde{\varphi}^\ast E_2^\vee=\bar{h}-E_j,\quad \text{and}\quad \tilde{\varphi}^\ast h^\vee=2h-E_i-3E_j.$$
    
\end{lem}
\begin{proof}
Write $\tilde\varphi^*E_i^\vee = ah+b_1E_1+b_2E_2$. 
The class $\tilde{\varphi}^\ast E_i^\vee$ is the strict transform of $g^\vee(E_i^\vee)$ and is hence a prime divisor.
By \cref{L:hbar} applied to $\widetilde{Y}^\vee$, we have $\tilde\varphi^*E_i^\vee+\tau^*\tilde\varphi^*E_i^\vee = \bar h$.
Computing $\tau^*$ with \cref{L:hbar} gives $4a+b_1+b_2 = 1$, and the coefficients of $h$ in $\tilde\varphi^*E_i^\vee$ and in $\tau^*\tilde\varphi^*E_i^\vee$ are $a$ and $1-a$. 
We show that $a\in\{0,1\}$.
Indeed, both classes are effective, and the coefficient of $h$ in the class of an effective divisor on $\widetilde{Y}$ is non-negative, since its image under~$\mu_*$ is an effective divisor on $Y$ and $\Pic(Y) = \IZ h$. 
Now, if $a = 0$, the prime divisor $\tilde\varphi^*E_i^\vee$ has class $b_1E_1+b_2E_2$, hence is contracted by $\mu$ and is equal to $E_1$ or $E_2$. If $a = 1$, the same applies to $\tau^*\tilde\varphi^*E_i^\vee$, so $\tilde\varphi^*E_i^\vee = \bar h-E_j$ for some $j$. 
Thus $\tilde\varphi^*E_i^\vee\in\{E_1,E_2,\bar h-E_1,\bar h-E_2\}$ for $i = 1,2$. 
The two classes $\tilde\varphi^*E_1^\vee$, $\tilde\varphi^*E_2^\vee$ are distinct, since $\tilde\varphi^*$ is injective.
They cannot be $\{E_j,\bar h-E_j\}$ for a single $j$, since then $\tilde\varphi^*(E_1^\vee+E_2^\vee) = \bar h = \tilde\varphi^*(h^\vee-E_1^\vee-E_2^\vee)$ would give $h^\vee = 2E_1^\vee+2E_2^\vee$ in $\Pic(\widetilde{Y}^\vee)$. Hence, we have $\tilde\varphi^*E_i^\vee=E_i\text{ or }\bar h-E_i$ up to relabelling.

This means that it suffices to exclude the two cases $\tilde{\varphi}^\ast E_i^\vee=E_i$ for both~$i$ and $\tilde{\varphi}^\ast E_i^\vee=\bar{h}-E_i$ for both~$i$.
Assume first that $\tilde\varphi^*E_i^\vee = E_i$ for both~$i$. 
This implies that $\tilde\varphi^*h^\vee = \tilde\varphi^*(\bar h^\vee+E_1^\vee+E_2^\vee) = h$. 
Since $\widetilde{Y}$ and $\widetilde{Y}^\vee$ are smooth and isomorphic in codimension one, restricting and applying $\tilde{\varphi}$ identifies $ H^0(\widetilde{Y}^\vee,\calO_{\widetilde{Y}^\vee}(h^\vee)) = H^0(\widetilde{Y},\calO_{\widetilde{Y}}(\tilde\varphi^*h^\vee)) =  H^0(\widetilde{Y},\calO_{\widetilde{Y}}(h)) =  H^0(Y,\calO_Y(h))$. 
Hence, the birational map $Y\dashrightarrow Y^\vee\subset\IP(W')\cong\IP^8$ is given by the complete linear system $|h|$ on $Y$, which embeds $Y$ in $\IP(W)\cong\IP^8$\,; so it is the restriction of a linear isomorphism $\IP(W)\cong\IP(W')$ and extends to an isomorphism $Y\cong Y^\vee$. 
If $\tilde\varphi^*E_i^\vee = \bar h-E_i$ for both $i$, then $\tilde\varphi^*h^\vee = 3\bar h-E_1-E_2 = \tau^*h$, and the same argument applied to the birational map $\tilde\varphi\circ\tau$ gives again $Y\cong Y^\vee$. 
This is a contradiction, since we assume $Y$ and $Y^\vee$ to be general, hence not isomorphic. 
\end{proof}

\subsubsection{The image of a general line}\label{SS:image}
Let $\ell\subset Y$ be a general line and define 
$$\varphi(\ell)= \mu^\vee(\overline{\tilde\varphi(\mu^{-1}(\ell))})\subset Y^\vee,$$
the closure of the image of $\ell$ under the birational map $Y\dashrightarrow Y^\vee$.
We show that this is well defined and compute its degree.
We denote by $\overline{Y}^\circ\subset\overline{Y}$ the locus where both $g\colon \widetilde{Y}\to \overline{Y}$ and $g^\vee\colon \widetilde{Y}^\vee\to \overline{Y}$ are isomorphisms.

\begin{lem}\label{L:generalline}
A general line $\ell$ of $Y$ is disjoint from $c$ and from the images in $Y$ of the exceptional locus of $g$, and $\mu^{-1}(\ell)\subset g^{-1}(\overline{Y}^\circ)$. In particular $\tilde\varphi$ is an isomorphism near $\mu^{-1}(\ell)$, so that $\varphi(\ell)$ is well defined, and $E_i\cdot\mu^{-1}(\ell) = 0$.
\end{lem}
\begin{proof}
It suffices to prove that a general line $\ell$ does not intersect the image in $Y$ of the locus where $g$ and $g^\vee$ are not isomorphisms. 
We use the description of the locus contracted by $g$ from the proof of \cref{P:small}.
Since at most a $1$-dimensional family of lines passes through a point on $Y$, the line $\ell$ misses any curve in $Y$, in particular $c$.
Similarly, the surface $\nu^{-1}(S)$ maps to the point $p$, through which pass at most a $1$-dimensional family of lines, so a general $\ell$ does not pass through~$p$. 

We now prove that $\ell$ does not intersect the image in $Y$ of the remaining two surfaces contracted by $g$.
Let $m$ be either a conic intersecting $c$ twice or a line intersecting $c$. 
Such $m$ are parametrised by a curve and they sweep out the other two surfaces contracted by $g$.
We prove that at most a $1$-dimensional family of lines meets $m$, which would complete the proof.
For this, we use that
\begin{equation}\label{E:finitelines}
\mbox{infinitely many lines of $Y$ pass through $x = U_2$ only if } \IP(U_2)\subset Z\ \mbox{ or }\ v_0\in\IP(U_2).
\end{equation}
This can be seen from the description of the fibres of the first quadric fibration given after \cref{def:1st-quadric}, since the lines with pivot $U_1$ are the lines contained in $\rho_1^{-1}(U_1)$.
We show that the former only happens for finitely many points of $m$.
Indeed, for any $m$ as above, it lies in $\Gr(2, U_3)$ for some $U_3\supset V_1$, so for every point $x=U_2\in m$ the line $\IP(U_2)$ is contained in the plane $\IP(U_3)$.
Were there infinitely many $U_2$ with $\IP(U_2)\subset Z$, we would have $\IP(U_3)\subset Z$, and since $[V_1]\in\IP(U_3)$, $Z$ would contain a line passing through $[V_1]$.
This is excluded by $[V_1]$ being general, see condition $[V_1]\notin B_A$ of \cref{tab:generality}.
Similarly, $v_0\in \IP(U_2)$ for at most two $U_2\in m$, unless $m$ has pivot $v_0$, in which case $m$ lies on the quadric surface $\rho_1^{-1}(v_0)$ and only finitely many lines pass through each point of $m$ other than a possible vertex of this quadric.

It remains to show that $\ell$ does not intersect the image in $Y$ of the locus over which $g^\vee$ is not an isomorphism. 
By \cref{P:small}, the locus of $\overline{Y}$ over which $g^\vee$ has positive-dimensional fibres is a curve $C^\vee\subset\overline{Y}$, and over its complement $g^\vee$ is finite and birational onto the normal variety $\overline{Y}$, hence an isomorphism by Zariski's main theorem. 
The preimage $g^{-1}(C^\vee)\subset \widetilde{Y}$ lies inside the union of the exceptional locus of $g$ and a curve. 
A general line $\ell$ does not intersect the image of this curve in $Y$, completing the proof.%
\end{proof}

\begin{prop}\label{P:conic}
Use the labelling of \cref{L:phi}. Let $\ell$ be a general line of $Y$ and $\tilde\ell \coloneqq  \mu^{-1}(\ell)\subset\widetilde{Y}$. Then $\tilde\varphi(\tilde\ell)\subset\widetilde{Y}^\vee$ is a smooth rational curve with
$$h^\vee\cdot\tilde\varphi(\tilde\ell) = 2, \qquad E_1^\vee\cdot\tilde\varphi(\tilde\ell) = 0, \qquad E_2^\vee\cdot\tilde\varphi(\tilde\ell) = 1,$$
and its image $\varphi(\ell) = \mu^\vee(\tilde\varphi(\tilde\ell))$ is a smooth conic of $Y^\vee$, disjoint from $\ell_1^\vee$ and meeting~$\ell_2^\vee$ in exactly one point. Moreover $\varphi(\ell)$ is a $\tau$-conic, contained in the quartic del Pezzo surface~$S_{M_4}$ with
$$M_4 = (u+V_1)^\perp\subset V_5', \qquad u \coloneqq  \sigma(\ell).$$
\end{prop}
\begin{proof}
By \cref{L:generalline}, $\tilde\varphi$ is an isomorphism near $\tilde\ell$, so $\tilde\varphi(\tilde\ell)$ is a smooth rational curve lying in the open subset $U^\vee \coloneqq  (g^\vee)^{-1}(\overline{Y}^\circ)$, which $\tilde\varphi$ identifies with $U\coloneqq g^{-1}(\overline{Y}^\circ)$, and for a divisor $D'$ on $\widetilde{Y}^\vee$ the intersection number $D'\cdot\tilde\varphi(\tilde\ell)$ equals $(\tilde\varphi^*D')\cdot\tilde\ell$, since the line bundles $\calO(D')|_{U^\vee}$ and $\calO(\tilde\varphi^*D')|_{U}$ correspond under $\tilde\varphi$. By \cref{L:phi}, $E_1^\vee\cdot\tilde\varphi(\tilde\ell) = E_i\cdot\tilde\ell = 0$, $E_2^\vee\cdot\tilde\varphi(\tilde\ell) = (\bar h-E_j)\cdot\tilde\ell = h\cdot\ell = 1$ and $h^\vee\cdot\tilde\varphi(\tilde\ell) = (2h-E_i-3E_j)\cdot\tilde\ell = 2$, since $\tilde\ell$ is disjoint from $E_1\cup E_2$. 
Moreover, we claim that $\tilde\varphi(\tilde\ell)$ is not contained in $E_1^\vee\cup E_2^\vee$.
Indeed, otherwise $\tilde\ell$ would lie in the prime divisor $\tilde\varphi^{-1}(E_k^\vee\cap U^\vee)$, whose class is $\tilde\varphi^*E_k^\vee\in\{E_i,\bar h-E_j\}$.
The first is impossible since $\tilde\ell\cap E_i = \varnothing$, and the second because $\mu$ maps this divisor onto a fixed hyperplane section of~$Y$, which does not contain the general line $\ell$ (lines cover $Y$). Hence $\tilde\varphi(\tilde\ell)$ is disjoint from $E_1^\vee$ and meets $E_2^\vee$ in a single reduced point. 
Thus, $\varphi(\ell)$ is an irreducible curve of degree $2$ in $Y^\vee$, \emph{i.e.}, a smooth conic.
Since $(\mu^\vee)^{-1}(\ell_2^\vee)\subset E_1^\vee\cup E_2^\vee$ and $\tilde\varphi(\tilde\ell)\cap E_1^\vee=\varnothing$, $\varphi(\ell)$ meets $\ell_2^\vee$ exactly in the image of the single point $\tilde{\varphi}(\tilde{\ell})\cap E_2^\vee$.
We must still show that $\varphi(\ell)$ is disjoint from $\ell_1^\vee$.
Since $\tilde{\varphi}(\tilde{\ell})\cap E_1^\vee=\varnothing$, $\varphi(\ell)$ can only intersect $\ell_1^\vee$ in the node $p^\vee$ of $c^\vee$, as the preimage of $p^\vee$ in $\widetilde{Y}^\vee$ also contains a surface lying in~$E_2^\vee$. 
We now show that $p^\vee\notin\varphi(\ell)$.
Let $N$ be the $2$-dimensional subspace associated to $p^\vee$.
The point $p^\vee$ lies in $S_{M_4}$ if and only if $u\in\IP(N^\perp)$.
Since the pivot of a general line is a general point of $Z_{V_5}$, the point $p^\vee$ does not lie on $S_{M_4}$ and neither do the two lines $\ell_1^\vee$ and~$\ell_2^\vee$, which are the two lines with pivot $V_1'$ and both pass through $p^\vee$.
Thus, it suffices to prove that $\varphi(\ell)\subset S_{M_4}$, which would mean that $p^\vee\notin\varphi(\ell)$ and hence that $\varphi(\ell)$ and $\ell_1^\vee$ are disjoint.

Let us show that $\varphi(\ell)\subset S_{M_4}$. Write $\ell = \IP(u\w T)$ with carrier $T$ and pivot $u=\sigma(\ell)$, so that $V_1\not\subset T$. 
The points $U_2\in\ell$ are sent to $U_2+V_1$ by $\tilde{\rho}$, and the image of $\ell$ is $L \coloneqq  \{U_3 \ \vert\ u+V_1\subset U_3\subset T+V_1\}$. 
Under the identification $\Gr(2,V_5/V_1) = \Gr(2,V_5'/V_1')$ the line $L$ becomes $L' = \{U_3' \ \vert\ M_2\subset U_3'\subset M_4\}$ with $M_2 \coloneqq  (T+V_1)^\perp$ and $M_4 \coloneqq  (u+V_1)^\perp$, both containing $V_1'$. A point $U_2'$ of $\varphi(\ell)$ not on $c^\vee$ satisfies $U_2'+V_1'\in L'$.
Hence $U_2'\subset M_4$ and $\varphi(\ell)\subset S_{M_4}$.

It remains to show that $\varphi(\ell)$ is a $\tau$-conic. By contradiction, let us assume this is not the case.
Since $\varphi_\ast([\ell]-[\iota(\ell)])=[\varphi(\ell)]-[\varphi(\iota(\ell))]$ and $\varphi_\ast$ is an isomorphism by \cref{C:transc}, it follows that the image of the morphism $\CH_0(F_H)^-\to \CH_1(Y)$ induced by the universal line is at most one-dimensional, as the loci of $\rho$- and $\sigma$-conics are rational~\cite{IM}.
Applying a Bloch--Srinivas argument to $\mathcal L\circ(\Delta_{F_H}-\Gamma_\iota)$, where $\mathcal L$ is the universal line, implies that the action of the universal line on $H^{2,0}(F_H)^-$ is zero, which is a contradiction to \cref{P:FH}(iv).%
\end{proof}

\subsubsection{The action of the involution}\label{SS:twoconics}
Keep the assumptions of \cref{P:conic} and let $\ell$ be a general line of $Y$, with pivot $u$ and node $n \coloneqq  \ell\cap\iota(\ell)$ of the $\sigma$-conic $\rho_1^{-1}(u) = \ell\cup\iota(\ell)$. Since $\iota(\ell)$ is also a general line, \cref{P:conic} applies to both $\ell$ and $\iota(\ell)$, and both conics $\varphi(\ell)$ and $\varphi(\iota(\ell))$ lie in the same del Pezzo surface $S_{M_4}$, $M_4 = (u+V_1)^\perp$, because the pivot $u$ is the same.
We now show that $\beta(\varphi(\ell))=\beta(\varphi(\iota(\ell)))$ and then show that $\iota$ interchanges $\alpha(\varphi(\ell))$ and $\alpha(\varphi(\iota(\ell)))$.

\begin{prop}\label{P:exchange}
    Let $\ell$ be a general line of $Y$. 
    Then $\beta(\varphi(\ell))=\beta(\varphi(\iota(\ell)))$ and the two points $\alpha(\varphi(\ell))$ and $\alpha(\varphi(\iota(\ell)))$ are interchanged by $\iota$. 
    In particular, $\beta(\varphi(\ell))$ depends only on the pivot $u=\sigma(\ell)$, and lies on the line $\IP(u+V_1)$. 
\end{prop}
\begin{proof}
    Let $y\coloneqq\beta(\varphi(\ell))$ and $z\coloneqq\beta(\varphi(\iota(\ell)))$. 
    First, notice that $y\neq [V_1]$ and $z\neq [V_1]$, as \cref{P:conic} shows that the conics $\varphi(\ell)$ and $\varphi(\iota(\ell))$ are $\tau$-conics. 
    Furthermore, $\varphi(\ell)\neq\varphi(\iota(\ell))$, since $\tilde\varphi$ restricts to an isomorphism on the open subset $U$ of the proof of \cref{P:conic}, which contains the distinct curves $\tilde\ell$ and $\widetilde{\iota(\ell)}\coloneqq\mu^{-1}(\iota(\ell))$ by \cref{L:generalline}, and since $\mu^\vee$ maps $\tilde\varphi(\tilde\ell)$ and $\tilde\varphi(\widetilde{\iota(\ell)})$ birationally onto $\varphi(\ell)$ and $\varphi(\iota(\ell))$.
    We claim that it suffices to prove that the planes $\langle\varphi(\ell)\rangle$ and $\langle\varphi(\iota(\ell))\rangle$ contain a common line, see also \cite[Lem.~4.8]{Zhang}.
    Indeed, since $Y^\vee$ contains no planes, $\langle \varphi(\ell)\rangle\cap S_{M_4}=\varphi(\ell)$ and $\langle \varphi(\iota(\ell))\rangle\cap S_{M_4}=\varphi(\iota(\ell))$, meaning that the two planes differ.
    Suppose now that the two quadric threefolds $Q_{M_5(\varphi(\ell))}$ and $Q_{M_5(\varphi(\iota(\ell)))}$ differ.
    Then, $\langle\varphi(\ell)\rangle\cap\langle\varphi(\iota(\ell))\rangle\subset Q_{M_5(\varphi(\ell))}\cap Q_{M_5(\varphi(\iota(\ell)))}=S_{M_4}$ is a contradiction to $\varphi(\ell)$ being smooth. 
    Hence, $\varphi(\ell)$ and $\varphi(\iota(\ell))$ are contained in the same quadric threefold.
    The pivot $u=\sigma(\ell)$ is general, and the line $\IP(u+V_1)$, which contains~$y$, misses $S_A$, meaning that $Q_{M_5(\varphi(\ell))}$ is of rank~$4$ and it can be checked that planes in a quadric threefold of rank~$4$ intersect in a line if and only if they lie on opposite rulings, proving that $\iota$ interchanges $\alpha(\varphi(\ell))$ and $\alpha(\varphi(\iota(\ell)))$.

    We now prove that $\langle \varphi(\ell)\rangle $ and $\langle \varphi(\iota(\ell))\rangle$ contain a common line. 
    By \cref{L:generalline}, $\tilde\varphi$ is an isomorphism around both $\tilde{\ell}$ and $\widetilde{\iota(\ell)}$, so the smooth curves $\tilde\varphi(\tilde{\ell})$ and $\tilde\varphi(\widetilde{\iota(\ell)})$ meet at~$e\coloneqq\tilde\varphi(\mu^{-1}(n))$, where $n$ is the intersection point of $\ell$ and $\iota(\ell)$. 
    In particular, the conics $\varphi(\ell)$ and $\varphi(\iota(\ell))$ intersect in $b\coloneqq\mu^\vee(e)$. 

    Next, the plane $\IP(V_1'\w M_4)$ meets the plane $\IP(V_1'\w V_1'^{\perp\omega_{Y^\vee}})$ containing $c^\vee$ along a line~$L$, and $S_{M_4}\cap c^\vee=L\cap c^\vee$. 
    Since $\ell$ is general, so are $M_4$ and $L$.
    Thus, $L\cap c^\vee$ consists of two distinct points $b_1\in\ell_1^\vee$ and $b_2\in\ell_2^\vee$, which are both different from the node $p^\vee$ of $c^\vee$.
    By \cref{P:conic}, $\varphi(\ell)\cap\ell_2^\vee$ is a single point, which lies in $S_{M_4}$, meaning it is precisely $b_2$. 

    If $b\neq b_2$, the two planes contain the two distinct points $b$ and $b_2$, and hence the line joining them. 
    If $b=b_2$, $e$ is a point of the fibre of $E_2^\vee=\IP(N_{\ell_2^\vee/Y^\vee})$ over $b_2$.
    The curves $\tilde\varphi(\tilde{\ell})$ and $\tilde\varphi(\widetilde{\iota(\ell)})$ are the strict transforms of $\varphi(\ell)$ and $\varphi(\iota(\ell))$ and both pass through~$e$, \emph{i.e.}, the tangent lines of $\varphi(\ell)$ and $\varphi(\iota(\ell))$ have the same image in $N_{\ell_2^\vee/Y^\vee}$.
    Since $\ell_2^\vee\cap S_{M_4}=\ell_2^\vee\cap\IP(V_1'\w M_4)$ is transverse, the projection $T_{b_2}S_{M_4}\to (N_{\ell_2^\vee/Y^\vee})_{b_2}$ is injective and hence the two conics are tangent at $b_2$ and the planes they span contain the common tangent line. 

    Notice that $\varphi(\ell)\subset S_{M_4}$ gives $y\in\IP(M_4^\perp)=\IP(u+V_1)$ and depends only on $u$, as $\ell$ and~$\iota(\ell)$ are exactly the lines with pivot $u$, proving the last statement.
\end{proof}

\subsubsection{The maps to the EPW sextic}\label{SS:deck}

We have now shown that the birational map $\varphi\colon Y \dashrightarrow Y^\vee$ sends a general line $\ell\subset Y$ to a $\tau$-conic $\varphi(\ell)\subset Y^\vee$ by \cref{P:conic} and that the induced rational map $F_1(Y)\dashrightarrow F(Y^\vee)\xrightarrow{\alpha} X$ commutes with the involution by \cref{P:exchange}.
We now prove that the composition $F_1(Y)\dashrightarrow F(Y^\vee)\xrightarrow{\alpha} X\xrightarrow{f} Z$ agrees with $\sigma\colon F_1(Y)\to Z$.%

Recall from \cref{P:exchange} that $\beta(\varphi(\ell))\in Z\cap(\IP(u+V_1)\setminus \{[V_1]\})$, where $u=\sigma(\ell)$. 
Consider $\pi_{V_1}\colon Z_{V_5}\dashrightarrow \IP(V_5/V_1)$, the linear projection from $[V_1]$. 
Since $[V_1]$ is general, it is a smooth point of $Z_{V_5}$ and the map is generically finite of degree $5$. 
Since the assignment $\ell\mapsto \beta(\varphi(\ell))$ defines a rational map $F_1(Y)\dashrightarrow Z_{V_5}$, which is constant on the fibres of $\sigma$, it descends to a rational map 
$$\gamma\colon Z_{V_5}\dashrightarrow Z_{V_5}\text{ satisfying }\gamma\circ\sigma=\beta\circ\varphi\text{ and }\pi_{V_1}\circ\gamma=\pi_{V_1}. $$
We show in \cref{L:S5} that this is the identity. 

\begin{lem}\label{L:S5}
The monodromy group of the projection $\pi_{V_1}\colon Z_{V_5}\dashrightarrow\IP^3$ is the full symmetric group $\mathfrak S_5$, and the only rational map $\gamma\colon Z_{V_5}\dashrightarrow Z_{V_5}$ with $\pi_{V_1}\circ\gamma = \pi_{V_1}$ is the identity. 
\end{lem}
\begin{proof}
By the choices made during the construction, we may assume that $Z_{V_5}$ is not covered by lines contained in $Z$ and is not contained in the locus where the Gauss map of $Z$ fails to be étale. 
We collect all the assumptions necessary in \cref{A:generality}.
Let $G\subset\mathfrak S_5$ be the monodromy group of $\pi_{V_1}$, \emph{i.e.}, the Galois group of the Galois closure of $L\coloneqq\IC(Z_{V_5})$ over $K\coloneqq\IC(\IP^3)$ acting on the five points of a general fibre.

The group $G$ is transitive since $Z_{V_5}$ is irreducible. For $p$ prime, a transitive subgroup of $\mathfrak S_p$ that contains a transposition is $\mathfrak S_p$.
Thus, it suffices to show that $G$ contains a transposition, which will be the local monodromy around a branch point at which the ramification is simple. 
Let $y\in Z_{V_5}$ be a general point, so that $y$ is a smooth point of $Z_{V_5}$ and of $Z$, $y$ does not lie on a line contained in $Z_{V_5}$, and the second fundamental form $\mathrm{II}_y$ of $Z$ at $y$, a quadratic form on the $4$-dimensional space $T_y Z$, is non-degenerate.
Indeed, the image of the Gauss map $\calG\colon Z\dashrightarrow\IP(V_6^\vee)$ is $Z^\vee$ and $\calG$ is birational, see \cref{SS:dual}.
Hence the Gauss map is étale at the general point of $Z$ and its differential at $y$ is $\mathrm{II}_y$.
Its restriction to~$T_y Z_{V_5}$ is the second fundamental form of $Z_{V_5}$, and it has rank at least $2$ since it is the restriction of a non-degenerate quadratic form to a hyperplane.

Let $M$ be a line in $\IP(T_y Z_{V_5})$ containing $y$. 
The intersection multiplicity of $M$ and $Z_{V_5}$ at $y$ is exactly $2$ if $\mathrm{II}_y(M)\neq 0$.
Such a line $M$ meets $Z_{V_5}$ in $4$ further points $y_1,\ldots, y_4$.
We claim that for general $M$ these are distinct points at which $M$ is transverse to $Z_{V_5}$, and which are smooth points of $Z_{V_5}$.

To see this, consider $Z_y\coloneqq Z_{V_5}\cap \IP(T_yZ_{V_5})$.
The intersection multiplicities of $M$ with~$Z_{V_5}$ agree with those of $M$ with $Z_y$.
Now, $Z_y$ is reduced.
Indeed, the hyperplane $\IP(T_yZ_{V_5})$ is tangent to $Z_{V_5}$ along any non-reduced component $D$ of $Z_y$, so that the Gauss map of~$Z_{V_5}$ contracts the surface $D$ to the point $[T_yZ_{V_5}]$. Since $y$ is a general point, the general fibre of the Gauss map of~$Z_{V_5}$ would then be $2$-dimensional, and its differential, the second fundamental form of~$Z_{V_5}$, would have rank at most $1$ at a general point, contradicting the bound on its rank obtained above.
Next, consider the linear projection away from $y$. 
Since the surface $Z_y$ is reduced and $\Sing Z_{V_5}$ is a curve, the linear projection is generically smooth. 
For any point whose fibre is smooth, the line $M$ passing through the points in the fibre of the linear projection satisfies the conditions of the claim.

We can now prove the existence of a transposition. 
Let $T$ be the closure in $Z_{V_5}\times Z_{V_5}$ of the pairs $(y,z)$ of distinct smooth points with $z\in\IP(T_yZ_{V_5})$.
Since $Z_{V_5}$ is not a cone, both projections have fibres of dimension at most $2$, so every component of $T$ dominates $Z_{V_5}$ under both projections. 
The pairs $(y,z)$ such that $y$ is general and $z$ is a residual point $y_i$ of a line $M$ as in the claim form a dense constructible subset of~$T$.
Hence their image under the second projection is a dense constructible subset of~$Z_{V_5}$, and therefore contains a dense open subset of~$Z_{V_5}$\,; since $[V_1]$ is a general point of~$Z_{V_5}$, it lies in this image.
Hence, we may assume that there exists a line $M$ as in the claim with $y_1=[V_1]$.
Then $\pi_{V_1}$ maps $M\setminus\{[V_1]\}$ to a point $b\in\IP^3$, and the fibre over $b$ is the divisor $2y+y_2+y_3+y_4$.
Near $y$, $\pi_{V_1}$ is finite of degree $2$ and the local monodromy around the branch divisor of $\pi_{V_1}$ near~$b$ is the transposition exchanging the two sheets through~$y$.
Hence $G$ contains a transposition, and therefore $G=\mathfrak S_5$. 

Finally, a rational map $\gamma$ with $\pi_{V_1}\circ\gamma = \pi_{V_1}$ is an automorphism of $L$ over $K$, and  $\operatorname{Aut}_K(L)=N_G(G_1)/G_1$, where $G_1$ is the stabiliser of one of the five points of a general fibre. For $G = \mathfrak S_5$, the stabiliser $\mathfrak S_4$ is its own normaliser, and $\gamma = \mathrm{id}$.
\end{proof}

\begin{prop}\label{P:normalize} 
The rational map $F_1(Y)\dashrightarrow X_{V_5}$, $\ell\mapsto\alpha(\varphi(\ell))$, coincides either with $\tilde\sigma$ or with $\iota\circ\tilde\sigma$.
\end{prop}
\begin{proof}
By \cref{L:S5} the rational map $\gamma$ is the identity, meaning that $\beta(\varphi(\ell))=\sigma(\ell)$.
 Hence $\alpha(\varphi(\ell))\in f^{-1}(\sigma(\ell)) = \{\tilde\sigma(\ell),\iota\tilde\sigma(\ell)\}$ for $\ell$ in a dense open subset $U\subset F_1(Y)$ on which $\ell\mapsto\alpha(\varphi(\ell))$ is defined. 
 The two loci in $U$ where $\alpha(\varphi(\ell)) = \tilde\sigma(\ell)$ and where $\alpha(\varphi(\ell)) = \iota\tilde\sigma(\ell)$ are closed  and cover~$U$.
 Since $F_1(Y)$ is irreducible \cite[Prop.~5.3]{DK-linear}, one of them is~$U$.
\end{proof}

Recall from \cref{SS:conics} that $\alpha$ is only determined up to composition with~$\iota$.
By \cref{P:normalize}, we may choose $\alpha$ such that
\begin{equation}\label{E:normalization}
\alpha(\varphi(\ell)) = \tilde\sigma(\ell)\qquad\mbox{for every general line } \ell \mbox{ of } Y,
\end{equation}
and we fix this choice from now on.

\section{\texorpdfstring{Anti-invariant zero-cycles on $X_{V_4}$}{Anti-invariant zero-cycles on XV4}}\label{S:motives}

Let $X$ be a double EPW sextic and $V_4\subset V_6$ a $4$-dimensional subspace, defining the double hyperplane section $X_{V_4}\coloneqq f^{-1}(\IP(V_4))$.
In this section we prove \cref{T:FH-intro}, in the more precise form of \cref{T:FH}.
When $A$ and $V_4$ are general, the surface $X_{V_4}$ is isomorphic to the surface $F_H$ of a suitable Gushel--Mukai fourfold, where $H\coloneqq\IP(V_4)$, and we use the geometric constructions of \cref{S:dual,S:FH}\,; a spreading argument then gives the result for every smooth double hyperplane section.

\subsection{The universal line}\label{SS:Shen}
Let $Y$ be a general Gushel--Mukai fourfold.
Via  the two projections $p\colon\calL_H\to F_H$ and $q\colon \calL_H\to Y_H$, 
 the universal line $\calL_H\subset F_H\times Y_H$  induces maps
$$\Phi_H\coloneqq q_\ast p^\ast\colon\CH_0(F_H)\to\CH_1(Y_H)\quad \text{and}\quad {}^t\Phi_H=p_\ast q^\ast\colon\CH_1(Y_H)\to\CH_0(F_H).$$
Pushing forward along the blow-down morphism $\mu_H\colon Y_H\to Y$ gives a map
$$\Phi_Y\coloneqq \mu_{H\ast}\circ\Phi_H\colon\CH_0(F_H)\to\CH_1(Y),\quad [\ell]\mapsto [\ell]. $$
We prove that $\Phi_Y$ induces an isomorphism  $\CH_0(F_H)^- \stackrel{\sim}{\longrightarrow}\CH_1(Y)_{\mathrm{hom}}$ by using results of Shen~\cite{Shen} that hold more generally for conic bundles over $\IP^3$.

\begin{prop}\label{P:Shen}
	Let $Y$ be a general Gushel--Mukai fourfold and let $H$ be a general hyperplane of $\IP(V_5)$. The map $\Phi_Y$ restricts to an isomorphism
	$$\Phi_Y\colon \CH_0(\FH)^-\stackrel{\sim}{\longrightarrow}\CH_1(Y)_\hom,$$
	whose inverse is $z\mapsto-\frac12\,{}^t\Phi_Y(z)$.
\end{prop}
\begin{proof}
	By \cref{P:FH}, $Y_H\to H\cong\IP^3$ is a flat conic bundle with smooth total space and degeneration divisor~$\Delta_H$, and the lines contained in the fibres of $Y_H$ over~$\Delta_H$ are parametrised by the smooth irreducible surface~$\FH$, with involution $\iota|_{\FH}$ (denoted $\sigma$ in \cite[\S 6]{Shen}).
	We do not use \cite[Thm.~6.8]{Shen}, whose Assumption~6.1(3) that the degeneration divisor have odd degree fails here, but only \cite[Lem.~6.6 and Lem.~6.7]{Shen}, whose proofs only use that the surface of lines is smooth and irreducible. They give
	$$\Phi_H\circ{}^t\Phi_H = -2\text{id} \ \mbox{ on } \CH_1(Y_H)_\hom, \qquad {}^t\Phi_H\circ\Phi_H = \iota_*-\text{id} \ \mbox{ on } \CH_0(\FH)_{\hom}.$$
	In particular, ${}^t\Phi_H = -\frac12\,{}^t\Phi_H\circ\Phi_H\circ{}^t\Phi_H = -\frac12(\iota_*-\text{id})\circ{}^t\Phi_H$ on $\CH_1(Y_H)_\hom$, so that ${}^t\Phi_H$ maps $\CH_1(Y_H)_\hom$ into $\CH_0(\FH)^-$. 
	This completes the proof, since  $\CH_1(Y_H)_{\mathrm{hom}}=\CH_1(Y)_{\mathrm{hom}}$.
\end{proof}

\begin{rmk}\label{R:Shen-motives}
	Let $t(\FH)^-$ be the anti-invariant part of the transcendental motive of $\FH$.
	Since $\CH_*(t(\FH)^-) = \CH_0(\FH)^-$ and $\CH_*(t(Y)(1)) = \CH_1(Y)_{\hom}$, \cref{P:Shen} combined with \cite[Lem.~1.1]{Huybrechts-K3motives} and \cite[Lem.~3.2]{Vial} shows that $\Phi_Y$ induces an isomorphism $f\colon t(\FH)^- \stackrel{\sim}{\longrightarrow} t(Y)(1)$, which can further be shown to be an isomorphism of quadratic space objects, where $t(\FH)^-$ is endowed with $-2$ times its intersection form, \emph{i.e.}, $f^{-1}=-\frac12\,{}^tf$.
	
	We also note that a similar statement holds for Fano varieties of lines on cubic fourfolds. Let $L_0$ be a general line in a smooth cubic fourfold $X$, and let $F_{L_0}$ be the surface of all lines in $X$ intersecting $L_0$, equipped with its natural involution.  Huybrechts' \cite[Thm.~1.1(ii)]{Huy23} can be upgraded to show that  the universal line induces an isomorphism $t(F_{L_0})^- \stackrel{\sim}{\longrightarrow} t(X)(1)$ of quadratic space objects, where $t(F_{L_0})^-$ is endowed with $-2$ times its intersection form.
	\end{rmk}

\subsection{The universal conic}\label{SS:universalconic}

Zhang \cite{Zhang} studied the Chow groups of $X$ via the construction of Iliev--Manivel using conics, and his results are recovered in \cite[\S 12.2]{FLMV} by means of the Franchetta property.
We collect the results we require below.
Let $P\subset F(Y^\vee)\times Y^\vee$ be the universal conic with projections $p^\vee$ and $q^\vee$, and consider the correspondence 
$$\Xi_{Y^\vee}\coloneqq \Gamma_{q^\vee}\circ {}^t\Gamma_{p^\vee}\circ \big(\tfrac{1}{m}\,\Delta_{F(Y^\vee)}\cdot\pr_1^\ast G\big)\circ {}^t\Gamma_\alpha $$
and its induced morphism
\begin{equation}\label{E:PsiZ}
\Psi_{Y^\vee}\colon \CH_0(X)\longrightarrow\CH_1(Y^\vee), \quad [y]\longmapsto[c]\ \mbox{ for any } c\in\alpha^{-1}(y),
\end{equation}
where $G$ is the Pl\"ucker class on $F(Y^\vee)$ and $m$ its degree on the general fibre of $\alpha$.
We note that the description $[y]\mapsto [c]$ for any $c\in\alpha^{-1}(y)$ holds only for a general point $y\in X$, which is sufficient, 
since $\CH_0(X)$ is generated by the classes of the points of any dense open subset of~$X$.

The correspondence ${}^t\Xi_{Y^\vee}\circ\Xi_{Y^\vee}\in\CH^2(X\times X)$ is $\frac{1}{m^2}$ times the correspondence $I^{Y^\vee}$ of \cite[\S 12.2]{FLMV}, and the class $({}^t\Xi_{Y^\vee}\circ\Xi_{Y^\vee})_\ast([y])$ admits a geometric description as the push-forward along $\alpha$ of $\frac{1}{m}G\cdot D_c$, where $D_c\subset F(Y^\vee)$ is the threefold of conics intersecting~$c$, for $c$ a general conic lying over~$y$.
The correspondence ${}^t\Xi_{Y^\vee}\circ\Xi_{Y^\vee}$ depends on~$Y^\vee$, but by \cite[Prop.~12.4]{FLMV} its symmetrisation
$$I\coloneqq\tfrac12\big({}^t\Xi_{Y^\vee}\circ\Xi_{Y^\vee}+(\iota\times\iota)^\ast({}^t\Xi_{Y^\vee}\circ\Xi_{Y^\vee})\big)\in\CH^2(X\times X)$$
commutes with~$\iota$, does not depend on the choice of~$Y^\vee$, and acts on $\CH_0(X)_\hom$ as ${}^t\Xi_{Y^\vee}\circ\Xi_{Y^\vee}$.
Moreover, $I$ is the restriction of a cycle $\calI$ on the relative square of the universal double EPW sextic (see the proof of \cite[Prop.~12.4]{FLMV})\,; we fix such a cycle and, for an arbitrary double EPW sextic~$X$, we denote by $I$ the restriction of $\calI$ to $X\times X$.

\begin{thm}[{\cite[Thm.~12.5 and its proof]{FLMV}}]\label{T:lambda}
Let $X$ be a double EPW sextic such that some Gushel--Mukai fourfold with Lagrangian $A^\perp$ contains no plane, \emph{e.g.}, $A$ general.
Then there is a rational number $\lambda\neq 0$, independent of $X$, such that
\begin{equation}\label{E:lambda}
	h^2\cdot I_\ast(\xi) = \lambda\,\xi\qquad\text{for all }\xi\in\CH_0(X)^-.
\end{equation}
\end{thm}

\begin{rmk}\label{R:Zhang}
Zhang \cite[Prop.~5.4]{Zhang} showed that, for $Y^\vee$ very general, the map $\Psi_{Y^\vee}$ vanishes on $\CH_0(X)^+_\hom$ and restricts to an isomorphism $\CH_0(X)^-\stackrel{\sim}{\to}\CH_1(Y^\vee)_\hom$\,; by \cite[Thm.~12.5]{FLMV}, this holds as soon as $Y^\vee$ contains no plane.
Since $I$ acts on $\CH_0(X)_\hom$ as ${}^t\Xi_{Y^\vee}\circ\Xi_{Y^\vee}$, \cref{T:lambda} shows that the inverse of the isomorphism $\Psi_{Y^\vee}\colon \CH_0(X)^-\stackrel{\sim}{\to}\CH_1(Y^\vee)_\hom$ is given by $z\mapsto\frac{1}{\lambda}\,h^2\cdot({}^t\Xi_{Y^\vee})_\ast(z)$.
\end{rmk}

\subsection{The main theorem}\label{SS:mainFH}

For a variety $W$ with an involution $\iota$, we write $\Delta_W^-\coloneqq\frac12(\Delta_W-\Gamma_\iota)$.

\begin{thm}\label{T:FH}
	Let $X$ be a double EPW sextic and let $j\colon X_{V_4}\to X$ be a smooth double hyperplane section.
	Then the push-forward
	$$j_\ast\colon\CH_0(X_{V_4})^-\longrightarrow\CH_0(X)^-$$
	is an isomorphism, with inverse $\frac{1}{\lambda}\,j^\ast\circ I_\ast$.
\end{thm}

\begin{proof}
	Assume first that $A$ and $V_4$ are general, and set $H\coloneqq\IP(V_4)$.
	By \cref{P:generality}(i), we may choose a hyperplane $V_5\supset V_4$ with $[V_5^\perp]\in(Z^\vee)^1$ and a general point $[V_1]\in\IP(V_5)\cap Z^1$ such that all the assumptions of \cref{tab:generality} hold for the Gushel--Mukai fourfold $Y\coloneqq Y_{V_5}$ and for the dual Gushel--Mukai fourfold $Y^\vee\coloneqq Y^\vee_{V_1}$ with Pl\"ucker point~$[V_1]$.
	In particular, the morphism $\tilde\sigma$ identifies the surface $F_H$ of~$Y$ with $X_{V_4}$ by \cref{P:FH}(ii).
The injectivity of $j_\ast$ follows from the commutativity of the diagram
	\begin{equation}\label{E:square}
	\xymatrix{
		\CH_0(X_{V_4})^-\ar[d]^{\wr}_{\Phi_Y}\ar[r]^{j_\ast} & \CH_0(X)^-\ar[d]^{\Psi_{Y^\vee}}\\
		\CH_1(Y)_\hom\ar[r]_{\varphi_\ast}^{\sim}& \CH_1(Y^\vee)_\hom,
	}
	\end{equation}
	in which $\Phi_Y$ and $\varphi_\ast$ are isomorphisms by \cref{P:Shen} and \cref{C:transc}.
That the diagram \eqref{E:square} commutes follows from the geometric analysis carried out in \cref{S:FH}.
Indeed, $\CH_0(F_H)^-$ is spanned by the classes $[\ell]-[\iota(\ell)]$ with $\ell\in F_H$ general, and for such~$\ell$, both $\ell$ and $\iota(\ell)$ are general lines of~$Y$ by our choice of~$V_1$ (see \cref{tab:generality}).
Both $\varphi_\ast\circ\Phi_Y$ and $\Psi_{Y^\vee}\circ j_\ast$ then send $[\ell]-[\iota(\ell)]$ to $[\varphi(\ell)]-[\varphi(\iota(\ell))]$\,: the former by \cref{L:generalline} and \cref{P:conic}, the latter by \eqref{E:PsiZ}, since $j(\ell)=\tilde\sigma(\ell)=\alpha(\varphi(\ell))$ by \eqref{E:normalization}, and likewise for~$\iota(\ell)$.

	Let now $B$ be the variety of pairs $(A,V_4)$ for which $X$ and $X_{V_4}$ are smooth, and consider the relative correspondences over~$B$\,:
	$$\Gamma_S\coloneqq\Delta_{X_{V_4}}^-\circ(\id-\tfrac{1}{\lambda}\,{}^t\Gamma_j\circ I\circ\Gamma_j)\circ\Delta_{X_{V_4}}^-\qquad\text{and}\qquad\Gamma_X\coloneqq\Delta_X^-\circ(\id-\tfrac{1}{\lambda}\,\Gamma_j\circ{}^t\Gamma_j\circ I)\circ\Delta_X^-.$$
	Both correspondences are well defined by the choice of $I$ made in \cref{SS:universalconic}.
	Since $I$ commutes with $\iota$ and $j_\ast j^\ast$ is multiplication by $h^2$, we have to show that $\Gamma_S$ acts as zero on $\CH_0(X_{V_4})$ and that $\Gamma_X$ acts as zero on $\CH_0(X)$.
		When $A$ is general, this holds for $\Gamma_X$ by \cref{T:lambda}, so that $\frac{1}{\lambda}\,j^\ast\circ I_\ast$ is a right inverse of $j_\ast$.
		If moreover $V_4$ is general, $j_\ast$ is injective by the commutativity of \eqref{E:square}, so that $\frac{1}{\lambda}\,j^\ast\circ I_\ast$ is the inverse of $j_\ast$, and so the claim holds for $\Gamma_S$.
	Let $\calS\to B$ be the universal double hyperplane section.
	For a point $s\in X_{V_4}$, the zero-cycle $\Gamma_{S\ast}[s]$ is the restriction of $\Gamma_S$ to the fibre over $s$ of the first projection $\calS\times_B\calS\to\calS$\,; by \cref{P:generality}(ii), the pairs $(A,V_4)$ to which the first part of the proof applies contain a dense open subset of~$B$, so that $\Gamma_{S\ast}[s]$ vanishes for $s$ in a dense open subset of $\calS$, hence for every $s\in\calS$ by \cite[Lem.~2.2]{FLMV}.
	As $\CH_0(X_{V_4})$ is spanned by the classes of points, $\Gamma_S$ acts as zero on $\CH_0(X_{V_4})$ for every $(A,V_4)\in B$\,; the same argument applies to~$\Gamma_X$.
\end{proof}

\section{\texorpdfstring{Invariant zero-cycles on $X_{V_4}$}{Invariant zero-cycles on XV4}}\label{S:Huy}

Let $X$ be a double EPW sextic and $X_{V_4}$ a smooth double hyperplane section. 
In this section we study the group of invariant zero-cycles on $X_{V_4}$. 
Recall the distinguished zero-cycle
$$o_X\coloneqq \frac{1}{12}h^4\in \CH_0(X), $$
which is of degree $1$ and invariant, since $h$ is.

Since the inclusion $j\colon X_{V_4}\to X$ commutes with $\iota$, the push-forward $j_\ast$ maps $\CH_0(X_{V_4})^+_\hom$ into $\CH_0(X)^+_{\mathrm{hom}}$.
Moreover, for $x\in X_{V_4}$, the zero-cycle $j_\ast([x]+[\iota(x)])$ is invariant of degree~$2$, hence agrees with $2o_X$ in $\CH_0(X)/\CH_0(X)^+_{\mathrm{hom}}$.
We now prove that the push-forward $\CH_0(X_{V_4})^+_\hom\to \CH_0(X)^+_{\mathrm{hom}}$ is non-zero for very general~$V_4$.

\begin{thm}\label{T:nonzero}
Let $X$ be a double EPW sextic. For very general $V_4\subset V_6$, the push-forward
$$j_\ast\colon\CH_0(X_{V_4})^+_\hom\longrightarrow \CH_0(X)^+_{\mathrm{hom}}$$
is non-zero.
\end{thm}
\begin{proof}
Consider the incidence variety $\calS \coloneqq  \{(V_4,y)\in\Gr(4,V_6)\times X \ \vert\ f(y)\in\IP(V_4)\}$. 
It is a $\Gr(3,5)$-bundle over $X$, hence smooth and irreducible of dimension $10$, with fibre $X_{V_4}$ over~$V_4$ under the proper morphism $p\colon \calS\to\Gr(4,V_6)$. 
Let $U\subset\Gr(4, V_6)$ be the non-empty open set over which the fibre $X_{V_4}$ is smooth and irreducible, and let $\calS_U\coloneqq p^{-1}(U)$. 
Since $\calS_U\to U$ is flat by miracle flatness, it is smooth, and so is $\calT\coloneqq \calS_U\times_U \calS_U\to U$.
Hence, $\calT$ is smooth and irreducible of dimension $12$.

Consider the correspondence $$\calZ\coloneqq \Gamma_{\pr_2}+\Gamma_{\iota\circ\pr_2}-2[\calS\times o_{X}]\in\chow_{10}(\calS\times X),$$
whose fibre over $s=(V_4,y)\in\calS$ is $z_s=[y]+[\iota(y)]-2o_{X}$.
A Hilbert scheme argument, as can be found in the proof of \cite[Prop.~1.4]{Voisin15}, shows that the set $\calN\subset\calT$ of pairs $(s_1,s_2)$ in a common fibre with $z_{s_1}=z_{s_2}$ in $\chow_0(X)$ is a countable union $\cup_k N_k$ of closed subsets of $\calT$.

For $V_4\in U$, the map $\CH_0(X_{V_4})^+_\hom\to \CH_0(X)^+_{\hom}$ vanishes if and only if $z_{s_1} = z_{s_2}$ for all $s_1,s_2$ in the fibre $p^{-1}(V_4)$, since $\CH_0(X_{V_4})^+_\hom$ is spanned by the differences $([y_1]+[\iota(y_1)])-([y_2]+[\iota(y_2)])$, \emph{i.e.}, if and only if the fibre $\calT_{V_4} = X_{V_4}\times X_{V_4}$ is contained in $\bigcup_kN_k$, or equivalently, in $N_k$ for some $k$. 
Set $B_k\coloneqq\{V_4\in U~|~\calT_{V_4}\subset N_k\}$, which is closed, since it is the complement of the image of the open subset $\calT\setminus N_k$ under the flat, hence open, morphism $\calT\to U$.
We need to show now that every $B_k$ is a proper closed subset of $U$. 
Suppose that $B_k=U$, \emph{i.e.}, $N_k=\calT$ for some $k$ and hence $z_{s_1}=z_{s_2}$ for all $(s_1,s_2)\in\calT$.
That would mean that $[y]+[\iota(y)]$ is constant along every $X_{V_4}$, $V_4\in U$.
Any two such surfaces $X_{V_4^1}$ and $X_{V_4^2}$ meet, since $\IP(V_4^1)\cap\IP(V_4^2)$ contains a line, which meets $Z$. 
Hence, $[y]+[\iota (y)]$ is constant for all $y$ in the image of $\calS_U\to X$, which is open and dense, and therefore $\CH_0(X)^+=\IQ o_X$.
Applying a Bloch--Srinivas argument to the correspondence $\frac{1}{2}(\Delta_X+\Gamma_\iota)-X\times o_X$ then implies that $H^{4,0}(X)=0$, which is a contradiction.
\end{proof}

\begin{rmk}\label{R:Rem1.3}
		Since any two points of $X$ lie on smooth surfaces $X_{V_4^1}$ and $X_{V_4^2}$ that meet, the images of $\CH_0(X_{V_4})^+_\hom\to\CH_0(X)^+_\hom$, for $V_4\in U$, span $\CH_0(X)^+_\hom$.
\end{rmk}

\section{\texorpdfstring{Products of anti-invariant divisors on $X_{V_4}$}{Products of anti-invariant divisors on XV4}}\label{SS:divisors}

Let $X$ be a double EPW sextic and $X_{V_4}\subset X$ a smooth double hyperplane section.
In this section, we study products of anti-invariant divisors on $X_{V_4}$. 

Denote by $j\colon X_{V_4}\to X$ the inclusion.
Since the smooth double hyperplane sections of double EPW sextics form a family with irreducible base, it follows from \cref{P:FH}(ii) and~(iv) and from invariance under deformation that $H^1(X_{V_4},\IQ)=0$ and that $H^2(X_{V_4},\IQ)^-$ is a Hodge structure of K3 type.
For $\alpha,\beta\in H^2(X,\IQ)^-$, the intersection number of $j^\ast\alpha$ and $j^\ast\beta$ is $\int_X h^2\alpha\beta$\,; by the hard Lefschetz theorem, this pairing is non-degenerate on $H^2(X,\IQ)$, hence on $H^2(X,\IQ)^-$, the two eigenspaces of $\iota$ being orthogonal.
Consequently, $j^\ast$ is injective on $H^2(X,\IQ)^-$ and the intersection form is non-degenerate on $j^\ast H^2(X,\IQ)^-$. 
Let $V\subset H^2(X_{V_4},\IQ)^-$ be the orthogonal complement of $j^\ast H^2(X,\IQ)^-$\,; the intersection form, being non-degenerate on $H^2(X_{V_4},\IQ)^-$, is then also non-degenerate on~$V$. 
Since the $(2,0)$-part of $H^2(X_{V_4},\IQ)^-$ is spanned by the restriction of the symplectic form of~$X$, the Hodge structure $V$ is of type $(1,1)$ and therefore consists of classes of divisors\,; as $H^1(X_{V_4},\IQ)=0$, we may regard $V$ as a subspace of $\chow^1(X_{V_4})^-$.

\begin{lem}\label{L:Thm1.2}
    We have $j_\ast(D\cdot j^\ast \delta)\in\IQ\,o_X$ for all $D\in\chow^1(X_{V_4})^-$ and all $\delta\in\chow^1(X)^-$.
\end{lem}
\begin{proof}
    We have $j_\ast(D\cdot j^\ast\delta)=\delta\cdot j_\ast(D)$, which lies in $\delta\cdot\chow_1(X)\subseteq S_1\chow_0(X)$ by \cite{CMP}, where $S_\bullet$ is Voisin's filtration \cite{Voisin-coisotropic}.
    By \cite[Thm.~3.1]{BL}, we have $S_1\chow_0(X)=\IQ o_X\oplus\chow_0(X)^-$.
    Since $\delta\cdot j_\ast(D)$ is invariant, it is a multiple of $o_{X}$.
\end{proof}

We now show that this does not extend to products of two arbitrary anti-invariant divisors on $X_{V_4}$ when $V_4$ is very general.
Since we will work with general~$A$ and very general~$V_4$, we may assume by \cref{P:generality}(i) that all the assumptions of \cref{tab:generality} hold, so that $X_{V_4}\cong F_H$ for a Gushel--Mukai fourfold~$Y$.

By \cref{P:FH}(iv), $ H^2(\FH,\IQ)^-$ is Hodge-isometric, up to the factor~$-2$, to $ H^4(Y_H,\IQ)_\prim$, the orthogonal in $ H^4(Y_H,\IQ)$ of the two algebraic classes $\rho_1^\ast h_H^2$ and $\rho_1^\ast h_H\cdot h_Y$, where $\rho_1\colon Y_H\to H$ is the conic bundle and $h_Y$ and $h_H$ are the polarisations on $Y$ and~$H$~\cite{BFKKMMT}.
The latter is isomorphic as a Hodge structure to the direct sum of the vanishing cohomology $ H^4(Y,\IQ)_{00}$, of rank $22$, defined as the orthogonal of the classes restricted from~$\Gr(2,V_5)$ \cite[Thm.~5.1]{DK-linear}, and of the $6$-dimensional space $ H^2(S_{V_4},\IQ)(-1)$ of algebraic classes coming from the quartic del Pezzo surface $S_{V_4}$, since $Y_H$ is the blow-up of $Y$ along~$S_{V_4}$, see \cref{P:FH}(i).

\medskip

Recall from \cref{SS:FHdef} that a line $\ell$ in $Y$ is a pair $(U_1,U_3)$.
For a line $\ell=(U_1,U_3)$ of $Y$ with pivot $U_1\subset V_4$, the intersection $\ell\cap\Gr(2,V_4)$ consists of the $2$-dimensional subspaces $U_2$ with $U_1\subset U_2\subset U_3\cap V_4$.
Hence it is the single point $U_3\cap V_4$ of $S_{V_4}$ if $U_3\not\subset V_4$, and it is $\ell$ itself if $U_3\subset V_4$, that is, if $\ell\subset S_{V_4}$.
Conversely, the pivot of every line of $S_{V_4}$ lies in $V_4$, so that the $16$ lines $m$ of the smooth quartic del Pezzo surface $S_{V_4}$ define $16$ points $x_m\in F_H$.
We obtain a rational map
$$F_H\dashrightarrow S_{V_4},\quad \ell\mapsto\ell\cap\Gr(2,V_4),$$
which is defined away from the points $x_m$.
We show that blowing up these $16$ points resolves this rational map. 

\begin{lem}\label{L:resolution}
Let $\epsilon\colon\Bl_{16}F_H\to F_H$ be the blow-up of $F_H$ at the $16$ points $x_m$, and let $E_m$ be the exceptional divisor over $x_m$.
Then the rational map $F_H\dashrightarrow S_{V_4}$, $\ell\mapsto\ell\cap\Gr(2,V_4)$, extends to a morphism $\psi\colon\Bl_{16}F_H\to S_{V_4}$, which maps $E_m$ isomorphically onto $m$.
\end{lem}
\begin{proof}
    Let $\calU_1\subset\calU_3$ be the two vector bundles on $F_H$ whose fibre at $\ell$ are the pivot and the carrier of $\ell$.
    We have $\calU_1\subset V_4\otimes\calO_{F_H}$, so we obtain a natural morphism $\calU_3/\calU_1\to \calO_{F_H}\otimes(V_5/V_4)$, which defines a section $t$ of $(\calU_3/\calU_1)^\vee\otimes(V_5/V_4)$, whose zero-locus consists of the $16$ points $x_m$. 
    It is smooth, since $N_{m/S_{V_4}}=\calO_m(-1)$ admits no non-zero global sections. 
    Consider now the universal line $p\colon P=\IP(\calU_3/\calU_1)\to F_H$. 
    We have a morphism $\calO_P(-1)\to p^\ast(\calU_3/\calU_1)\to V_5/V_4\otimes\calO_P$.
    Its zero locus $I\coloneqq\{(\ell, U_2)~|~U_2\subset V_4\}\subset P$ is the closure of the graph of $F_H\dashrightarrow S_{V_4}$, and since the section $t$ is regular, \cite[\S B.8.2]{Fulton} shows that $I$ is the blow-up of $F_H$ in the $16$ points $x_m$.
    Furthermore, it can be seen directly that the induced morphism to $S_{V_4}$ maps $E_m$ isomorphically to $m$.
\end{proof}

Define
$$\Gamma_a\coloneqq\epsilon_\ast\psi^\ast a\text{ and } D_a\coloneqq\Gamma_a-\iota\Gamma_a,~a\in\chow^1(S_{V_4}). $$
While this description differs slightly from the one given in \cite{BFKKMMT}, we claim that the divisors $D_a\in\chow^1(F_H)^-$ span the orthogonal complement of $j^\ast H^2(X,\IQ)^-$ in $H^2(F_H,\IQ)^-$. 
This description makes computing their products easier and the claim that these indeed span $(j^\ast H^2(X,\IQ)^-)^\perp$ follows from the computation.

\begin{lem}\label{L:Gamma}
    Let $a\in\chow^1(S_{V_4})$, let $m$ be a line on $S_{V_4}$, and let $\zeta\coloneqq \epsilon_\ast\psi^\ast[\mathrm{pt}]$ be the pullback of the class of a point. 
    Then 
    $$\Gamma_a+\iota\Gamma_a=\deg(-K_{S_{V_4}}\cdot a)h\text{ and }\Gamma_m\cdot h=\zeta-x_m+\iota(x_m).$$
    Furthermore, $j_\ast\zeta^+=6o_{X}$.
\end{lem}
\begin{proof}
    A standard argument involving the universal line on $F_1(Y)$ shows that for general~$V_4$, a line $m\subset S_{V_4}$ is a general line.
    In particular, a general point on $m$ is a general point of $Y$ and hence $6$ lines with distinct pivots pass through it.

Since $\chow^1(S_{V_4})$ is spanned by lines, it suffices to prove the equations for $a=m$.
By \cref{L:resolution}, $\psi^{-1}(U_2)$ consists of the point of $E_m$ over $U_2$ and the other $5$ points, so $\psi$ is of degree $6$.
Hence $\psi^\ast m=E_m+\tilde{\Gamma}_m$ for a reduced $\tilde{\Gamma}_m$ mapping to $\Gamma_m$.

Let $U_1$ be the pivot of $m$ and $U_3$ its carrier and let $C\coloneqq \Delta_H\cap\IP(U_3)$.
The pivot of any line meeting $m$ at $U_2$ lies in $\IP(U_2)$, so $f$ maps $\Gamma_m$ to $C$ and $f^\ast C=h$.
For a general $U_2\in m$, $\IP(U_2)$ meets $C$ transversally in $U_1$ and the pivots $u_1,\ldots,u_5$ of the other five lines through~$U_2$.
Since the pivots are distinct, $\Gamma_m\to C$ is birational and $\Gamma_m+\iota\Gamma_m=f^\ast C=h$.

    We compute $\Gamma_m\cdot h$.
    Let $U_2\in m$ be a general point and consider the intersection $\Delta_H\cap \IP(U_2)$.
    It is of degree $6$ and the points of $\Gamma_m$ lying over it are the points corresponding to the five lines $\ell_i$ that pass through $U_2$ other than $m$, as well as the point $\iota(x_m)$ lying over $U_1$.
    Since it is of degree $6$, these points each have multiplicity $1$ and we have 
    $h\cdot\Gamma_m=\sum_i\ell_i+\iota(x_m)=\zeta-x_m+\iota(x_m)$.

    Finally, using $\Gamma_m\cdot h=\zeta-x_m+\iota(x_m)$ we see $(\Gamma_m+\iota\Gamma_m)\cdot h=\zeta+\iota(\zeta)$, but we also obtain $\Gamma_m+\iota\Gamma_m=h$ by the first equation. 
    Hence $j_\ast\zeta^+=\frac{1}{2}j_\ast(h^2|_{F_H})=6o_{X}$.
\end{proof}

\begin{lem}\label{L:classes1-on-FH}
    Let $a,b\in\chow^1(S_{V_4})$, and  let $\zeta\coloneqq \epsilon_\ast\psi^\ast[\mathrm{pt}]$ be the pullback of the class of a point. 
    Then we have
    $$\Gamma_a\cdot\Gamma_b=\deg(a\cdot b)\zeta + \sum_m\deg(a\cdot m)\deg(b\cdot m) x_m \text{ in }\chow_0(F_H).$$
\end{lem}
\begin{proof}
    We know that $\epsilon^\ast\epsilon_\ast D=D+\sum_m\deg(D\cdot E_m)E_m$ for every divisor class $D$ on $\Bl_{16}F_H$, where $E_m$ is the exceptional divisor that is contracted to $x_m$.
    Furthermore, since $\psi$ maps $E_m$ isomorphically to $m$, we have $\deg(\psi^\ast a\cdot E_m)=\deg(a\cdot m)$. 
    Then, we obtain 
    $$\epsilon^\ast(\Gamma_a\cdot\Gamma_b)=(\psi^\ast a+\sum_m\deg(a\cdot m)E_m)(\psi^\ast b+\sum_m\deg(b\cdot m)E_m). $$
    Expanding and applying $\epsilon_\ast$ shows the equation. 
\end{proof}

\begin{prop}\label{P:anti-invariant-intersection}
    Let $a,b\in\chow^1(S_{V_4})$.
    Then we have 
    \begin{equation}\label{E:products}j_\ast(D_a\cdot D_b)=12\left(2\deg(a\cdot b)-\deg(K_{S_{V_4}}\cdot a)\deg(K_{S_{V_4}}\cdot b)\right)o_{X}+4\sum_m\deg(a\cdot m)\deg(b\cdot m)x_m^+,\end{equation}
    where $x_m^+$ denotes the invariant part of the zero-cycle $x_m$.
    In particular, the map $a\mapsto \frac{1}{4}D_a$ is injective and the intersection form agrees up to a factor of $-\frac{1}{2}$ with the intersection form on $H^4(Y_H,\IQ)_\prim$ restricted to the orthogonal projection of the image of $H^2(S_{V_4},\IQ)$ under the blow-up formula to $H^4(Y_H,\IQ)_\prim$.  
    Furthermore, we have 
    $$\Span\{j_\ast(D_a\cdot D_b)\}_{a,b\in\chow^1(S_{V_4})}=\Span\{{x_m^+-\frac{3}{2}o_{X}}\}. $$
\end{prop}
\begin{proof}
    Since $j_\ast(D_a\cdot D_b)$ is invariant, we may take the invariant parts in the following equation. 
    Since $D_a=2\Gamma_a-(\Gamma_a+\iota\Gamma_a)=2\Gamma_a+\deg(K_{S_{V_4}}\cdot a)h$ by \cref{L:Gamma}, we compute
    $$\begin{aligned}j_\ast(D_a\cdot D_b)={}&4j_\ast (\Gamma_a\cdot \Gamma_b)^+-2j_\ast(\Gamma_a\cdot(\Gamma_b+\iota\Gamma_b))^+-2j_\ast(\Gamma_b\cdot(\Gamma_a+\iota\Gamma_a))^+\\
    &+\deg(K_{S_{V_4}}\cdot a)\deg(K_{S_{V_4}}\cdot b)h^4.\end{aligned}$$
    Using \cref{L:classes1-on-FH} and \cref{L:Gamma} again, we obtain \cref{E:products}.
    Now, recall that $S_{V_4}$ is the blow-up of $5$ points of $\IP^2$ and hence $\CH^1(S_{V_4})$ is spanned by the pull-back $l$ of the class of a line on $\IP^2$ and the five exceptional curves $e_1,\ldots,e_5$.
    There are $3$ types of lines on $S_{V_4}$\,:
    \begin{itemize}
        \item the exceptional lines $e_i$,
        \item the $10$ strict transforms $l-e_i-e_j$ of lines through two of the points,
        \item and the strict transform $2l-\sum_i e_i$ of the conic through all five points.
    \end{itemize}
    A direct check then shows that
    \begin{equation}\label{E:independence} \sum_m\deg(a\cdot m)\deg(b\cdot m)=-4\deg(a\cdot b)+2\deg(K_{S_{V_4}}\cdot a)\deg(K_{S_{V_4}}\cdot b).\end{equation}
    This shows that
    $$ \deg(D_a\cdot D_b)=8\deg(a\cdot b)-4\deg(K_{S_{V_4}}\cdot a)\deg(K_{S_{V_4}}\cdot b),$$
    which defines a negative definite form on $\chow^1(S_{V_4})$, which agrees up to a factor of $\frac{1}{4}$ in each factor with the form obtained in \cite[Prop.~20]{BFKKMMT}.
    Equation \cref{E:independence} also shows that $j_\ast(D_a\cdot D_b)=4\sum_m\deg(a\cdot m)\deg(b\cdot m)\,(x_m^+-\frac{3}{2}o_X)$, proving the inclusion 
    $$\Span\{j_\ast(D_a\cdot D_b)\}_{a,b\in\chow^1(S_{V_4})}\subset\Span\{{x_m^+-\frac{3}{2}o_{X}}\}. $$

    It remains to prove the reverse inclusion. Set $u_i\coloneqq e_i+\frac12(l-\sum_ke_k)$ for $i=1,\ldots,5$\,; together with $-K_{S_{V_4}}$, these form a basis of $\chow^1(S_{V_4})$. For a line $m$, set $\varepsilon_i(m)\coloneqq 2\deg(u_i\cdot m)$\,; this defines a bijection between the $16$ lines and the vectors $\varepsilon\in\{\pm1\}^5$ with $\prod_i\varepsilon_i=-1$. 
    Using $\deg(-K_{S_{V_4}}\cdot m)=1$, \cref{E:products} and \cref{E:independence} show that 
    $$j_\ast (D_{u_i}\cdot D_{u_j})=\sum_m\varepsilon_i(m)\varepsilon_j(m)(x_m^+-\frac{3}{2}o_X)\text{ for }i<j $$
    and 
    $$j_\ast(D_{-K_{S_{V_4}}}\cdot D_{u_i})=2\sum_m\varepsilon_i(m)(x_m^+-\frac{3}{2}o_X),\quad j_\ast (D_{u_1}\cdot D_{u_1})=\sum_m(x_m^+-\frac{3}{2}o_X).$$
    The $16$ functions $m\mapsto \prod_{i\in I}\varepsilon_i(m)$ for $|I|\leq 2$ are the characters of $\{\varepsilon~|~\prod_i\varepsilon_i=1\}\cong(\IZ/2\IZ)^4$, up to a sign, transported to the coset $\{\varepsilon~|~\prod_i\varepsilon_i=-1\}$.
    Hence, they are linearly independent, so that the $16$ classes in the last two displays span the same subspace as the $x_m^+-\frac{3}{2}o_X$.   
\end{proof}

We now prove the main result of this section, which is that the products of anti-invariant divisors are not all multiples of $o_{X}$.

\begin{prop}\label{P:not-all-o}
    Let $A$ be general.
    For very general $V_4$, some $x_m^+$ is not a multiple of~$o_{X}$.
    In particular, the image of $\chow^1(X_{V_4})^-\otimes \chow^1(X_{V_4})^-\xrightarrow{\cdot}\chow_0(X_{V_4})\xrightarrow{j_\ast}\chow_0(X)$ is not contained in $\IQ o_X$ for very general $V_4$.
    Furthermore, the classes $j_\ast D_a$, $a\in\chow^1(S_{V_4})$, do not all vanish for very general $V_4$.%
\end{prop}
\begin{proof}
    We have $x_m^+=\frac{1}{2}f^\ast[\sigma(m)]$, \emph{i.e.}, $x_m^+$ depends only on the pivot $\sigma(m)$. 
    The set of points $u\in Z$ with $f^\ast[u]\in\IQ o_X$ is a countable union of closed subsets, so the assumption that this holds for the very general point $u\in Z$ would imply that $\CH_0(X)^+_{\mathrm{hom}}=0$, which is a contradiction, as in the proof of \cref{T:nonzero}.

    It remains to show that the pivot of a line on a very general $S_{V_4}$ is a very general point of $Z$.
    Consider the incidence $J\coloneqq \{(V_4, V_5, m)~|~V_4\subset V_5, [V_5^\perp]\in(Z^\vee)^1, m\subset S_{V_4}\}$.
    It is a $\IP^1$-bundle over the relative Fano variety of lines of $Y_{V_5}$, implying that it is irreducible of dimension 8.
    Its projection to $\Gr(4, V_6)$ is generically finite, and that to $Z$ is dominant, so the pivot of a line on a very general $S_{V_4}$ is a very general point of $Z$.
    Applying \cref{P:anti-invariant-intersection} then shows that the span of the classes $j_\ast(D_a\cdot D_b)$ is not contained in $\IQ o_X$.

    Assume that the locus where the classes $j_\ast D_a$, $a\in\CH^1(S_{V_4})$, all vanish is not contained in a countable union of proper closed subsets. 
    A Hilbert scheme argument shows that these classes then vanish for all $V_4$ in the dense open subset of $\Gr(4,V_6)$ given by \cref{P:generality}(i). By \cref{L:Gamma}, we then have $0=h\cdot j_\ast D_m=2j_\ast\zeta^--4x_m^-$ for every line $m\subset S_{V_4}$.
    The class $j_\ast\zeta$ is independent of $V_4$, since it is the sum of the $6$ classes of lines passing through a general point of $Y_{V_5}$ and $Y_{V_5}$ is rationally connected. 
    Since a line on a very general $S_{V_4}$ is a very general line of $Y_{V_5}$, it follows that $[x]-[\iota(x)]=[\tilde{\sigma}(m)]-[\iota\tilde{\sigma}(m)]$ is constant for very general~$x\in X_{V_5}$. 
    Since two very general points $x,x'\in X$ lie in a common $X_{V_5}$, this implies that $\dim_\IQ\CH_0(X)^-\leq 1$.
    Applying a Bloch--Srinivas argument to the correspondence $\Delta_X-\Gamma_\iota$ implies that $H^{2,0}(X)=0$, which is a contradiction. 
\end{proof}

\begin{rmk}\label{R:twodim}
    \cref{P:not-all-o} shows that at least one $x_m^+$ is not a multiple of $o_X$ for general~$X$ and very general $X_{V_4}$.
    In particular, when $\rho(X)\geq 2$, we have $j^\ast \CH^1(X)^-\neq 0$ and \cref{L:Thm1.2} shows that in this case the image of $\CH^1(X_{V_4})^-\otimes\CH^1(X_{V_4})^-\to \CH_0(X_{V_4})\xrightarrow{j_\ast}\CH_0(X)$ is at least two-dimensional, since $h^2\delta^2\neq 0$ for any non-zero $\delta\in\CH^1(X)^-$.
    We expect that this already holds when $\rho(X)=1$, for which it would suffice to prove that for very general $V_4$ not all $x_m^+$ are equal.
\end{rmk}

\section{A general conjecture}\label{S:conj}

Let $X$ be a hyper-K\"ahler variety of dimension~$2n$ with symplectic form~$\omega$, and let $j\colon S\to X$ be a smooth projective surface with $H^1(S,\IQ)=0$, endowed with an involution such that $H^{2,0}(S)^-=\IC\,j^\ast\omega$.
\cref{conj} below implies that $j_\ast\colon\CH_0(S)^-\to\CH_0(X)$ is injective and that its composition with the projection onto the summand $\CH_0(X)_{(2)}$ of the expected canonical splitting $\CH_0(X)=\bigoplus_{s=0}^{n}\CH_0(X)_{(2s)}$ of the conjectural Bloch--Beilinson filtration is an isomorphism, as is the case for $F_{L_0}\subset F$ \cite[Thm.~1.1(ii)]{Huy23} and for $X_{V_4}\subset X$ (\cref{T:FH}).
Here, we do not assume the existence of a canonical splitting of the conjectural Bloch--Beilinson filtration on $\CH_0(X)$.
By \cite[Conj.~2]{Vial-birational}, $\CH_0(X)_{(2)}$ should be the Chow group of zero-cycles of the primitive part of the birational motive~$\h^\circ(X)$ of~$X$, considered as a co-algebra object.
Since only zero-cycles are involved, birational motives are the natural framework.
We use freely the language of \cite{Vial-birational}.

\begin{conj}\label{conj}
	 The morphism $j_\ast\colon\h^\circ(S)^-\to\h^\circ(X)$ admits a retraction $r\colon\h^\circ(X)\to\h^\circ(S)^-$ such that the co-induced morphism
	$$\gamma\colon \h^\circ(X)\stackrel{\sim}{\longrightarrow}\Sym^{\leq n}\h^\circ(S)^-,\qquad [x]\longmapsto\big(1,\ r_\ast[x],\ (r_\ast[x])^{\times 2}, \ \ldots\ ,\ (r_*[x])^{\times n}\big),$$
	is an isomorphism of co-algebra objects.
\end{conj}

The morphism $\gamma$ is a morphism of co-algebra objects if and only if $(r_\ast[x])^{\times(n+1)}=0$ in $\CH_0(S^{n+1})$ for all points $x\in X$, which is a relation of Beauville--Voisin type.

\begin{rmk}
	\cref{conj} only concerns zero-cycles, and does not account for the fact, established in \cref{L:Thm1.2} and \cite[Thm.~1.2]{Huy23}, that certain products of anti-invariant divisors on~$S$ push forward to multiples of a single class in $\CH_0(X)$.
	It is not clear whether this could be specific to fourfolds.
	Indeed, for $D\in\CH^1(S)$ and $\delta\in\CH^1(X)$, the class $j_\ast(D\cdot j^\ast\delta)=\delta\cdot j_\ast D$ lies in the step $S_{n-1}\CH_0(X)$ of Voisin's filtration by \cite{CMP}, at least when $X$ is of $\mathrm{K3}^{[n]}$-type.
	For $n=2$, the group $S_1\CH_0(X)$ is expected to be $\CH_0(X)_{(0)}\oplus\CH_0(X)_{(2)}$, and this is what the proof of \cref{L:Thm1.2} uses\,; for $n\geq3$, however, $S_{n-1}\CH_0(X)$ is expected to be $\bigoplus_{s\leq n-1}\CH_0(X)_{(2s)}$ \cite[Conj.~2 and Conj.~7.2]{Vial-birational}.
\end{rmk}

\begin{thm}\label{thm:motivic-conj}
\cref{conj} holds in the following two cases\,:
\begin{enumerate}[(i)]
	\item $X$ is the Fano variety of lines $F$ of a smooth cubic fourfold, and $S=F_{L_0}$ is the surface of lines meeting a general line~$L_0$\,;
	\item $X$ is a double EPW sextic, and $S=X_{V_4}$ is a smooth double hyperplane section.
\end{enumerate}
\end{thm}

\begin{proof}
In both cases, $S$ satisfies the assumptions of the conjecture\,; see \cite[\S\S 1.2 and~3]{Huy23} for $F_{L_0}$, and \cref{SS:divisors} for $X_{V_4}$.
By \cite[Lem.~2.2(b)]{Vial-birational},  a morphism of birational motives over~$\IC$ is an isomorphism as soon as it induces a bijection on Chow groups of zero-cycles.

We first note that $\h^\circ(X)$ admits a co-multiplicative birational Chow--K\"unneth decomposition $\h^\circ(X)=\h^\circ_0(X)\oplus\h^\circ_2(X)\oplus\h^\circ_4(X)$ such that the morphism $\h^\circ(X)\to\Sym^{\leq 2}\h^\circ_2(X)$ co-induced by the projector $\varpi_2$ onto $\h^\circ_2(X)$ is an isomorphism of co-algebra objects.
For $X=F$, this is \cite[Thm.~5.5]{Vial-birational}, and $\varpi_2$ acts on $\CH_0(F)$ as the projector onto the summand $\CH_0(F)_{(2)}$ of Shen and Vial \cite[Rem.~4.7]{Vial-birational}.
For $X$ a double EPW sextic, let $\{\pi^{2i}_X\}$ be the generically defined Chow--K\"unneth decomposition of \cite[Prop.~10.1]{FLMV}\,; it is self-dual, commutes with~$\iota$, satisfies $\pi^8_X=X\times o_X$, and is multiplicative \cite[Thm.~10.11]{FLMV}.
Hence $\varpi_i\coloneqq\pi^{8-i}_X|_{\IC(X)\times X}$ defines a co-multiplicative birational Chow--K\"unneth decomposition \cite[\S 4.2]{Vial-birational}.
Moreover, $\varpi_2$ acts on $\CH_0(X)$ as the projector onto $\CH_0(X)^-$, since $\pi^{6,+}_X=\frac{1}{12}\,h\times h^3$ acts as zero on $\CH_0(X)$  and $(\pi^{6,-}_X)_\ast\CH_0(X)=\CH_0(X)^-$ \cite[Prop.~10.6]{FLMV}.
Finally, the reduced co-multiplication $\h^\circ_4(X)\to\Sym^2\h^\circ_2(X)$ is the image in birational motives of the transpose of the isomorphism $\mu_X\colon\Sym^2\h^2(X)\to\h^4(X)$ of \cite[Thm.~10.4]{FLMV}, and is therefore an isomorphism. We then conclude as in the proof of \cite[Thm.~5.5]{Vial-birational} that $\h^\circ(X)\to\Sym^{\leq 2}\h^\circ_2(X)$ is an isomorphism of co-algebra objects.

Second, the morphism $\psi\coloneqq\varpi_2\circ j_\ast\colon\h^\circ(S)^-\to\h^\circ_2(X)$ induces a bijection on zero-cycles, by \cite[Thm.~1.1(ii)]{Huy23} if $S=F_{L_0}$, and by \cref{T:FH} if $S=X_{V_4}$\,; it is therefore an isomorphism.
Hence $r\coloneqq\psi^{-1}\circ\varpi_2$ is a retraction of $j_\ast$, and the morphism co-induced by~$r$ is the composition of the isomorphism $\h^\circ(X)\to\Sym^{\leq 2}\h^\circ_2(X)$ with $\Sym^{\leq 2}\psi^{-1}$, hence an isomorphism of co-algebra objects.
\end{proof}
\begin{rmk}
 In the proof of \cref{thm:motivic-conj}, it may seem that the retraction $r$ is given by formal arguments. This is however not the case, since in order to prove that $\psi$ is an isomorphism, both \cite[Thm.~1.1(ii)]{Huy23} and \cref{T:FH} proceed by producing a correspondence inducing the inverse. Specifically, for $X=F$, the inverse of $\psi$ is induced by the map $[L]\mapsto-\frac{1}{2}\,[F_L]|_{F_{L_0}}$, where $F_L\subset F$ is the surface of lines meeting~$L$ \cite[Lem.~4.3 and Thm.~1.1(ii)]{Huy23}\,; hence $r=-\frac{1}{2}\,j^\ast\circ I^F_\ast\circ\varpi_2$, where $I^F\in\CH^2(F\times F)$ is the incidence correspondence $\{(L,L')\mid L\cap L'\neq\varnothing\}$.
 For $X$ a double EPW sextic, we have $\psi=j_\ast$, so that $r=\frac{1}{\lambda}\,j^\ast\circ I_\ast\circ\Delta_X^-$ by \cref{T:FH}.
 In fact, in both cases, the retraction $r$ is given by $$r=\frac12\,j^\ast\circ \mathfrak L_\ast$$ for the generically defined representative $\mathfrak L\in \CH^2(X\times X)$ of the Beauville--Bogomolov form\,; see \cite[(107) and Thm.~19.2]{SV} and \cite[Thm.~1.10]{FLV1} for $X=F$, and \cite[Cor.~10.15 and the proof of Thm.~12.5]{FLMV} for double EPW sextics. 
\end{rmk}

\appendix

\section{On the generality assumptions}\label{A:generality}

Recall from \cref{SS:mainFH} that we make the choices in the following order: we choose a general~$A$, then a general $V_4$, then $V_5$, and finally $V_1$.
This defines successively a double EPW sextic $X_A$, a double hyperplane section $X_{A,V_4}$,
a Gushel--Mukai fourfold $Y_{A,V_5}$ such that $X_{A,V_4}=F_H$, where $H=\IP(V_4)$, and finally a dual Gushel--Mukai fourfold $Y_{\Ap,V_1^\perp}$.
The choices are made in this order to make sure that $A$ and $V_4$ are as general as possible, as they define the objects $X_A$ and $X_{A,V_4}$, which are the main objects \cref{T:FH} concerns.
The other two choices are only necessary for the proof of \cref{T:FH}. 

The choices of $A,V_4,V_5,$ and $V_1$ must satisfy certain conditions, most of which are general conditions. 
In particular, all assumptions on $A$ and $V_4$ are general conditions.
The problem is that we must also assume that $V_4\subset V_5$ and $V_1\subset V_5$ when choosing $V_5$ and $V_1$. 
Hence, it is not a priori clear that these choices can be made simultaneously.
Proving this is the aim of this appendix. 

A list of all the assumptions can be found in \cref{tab:generality}. 
As announced in the introduction, the Lagrangian subspace $A$ is kept in the notation in this appendix\,; otherwise, the notation is the same as in the body of the article, apart from $W_A$, $B_A$, and $R_A$.
We define $R_A$ to be the union of $S_A$ and the locus where the Gauss map of $Z_A$ is not étale, $B_A$ to be the union of lines contained in $Z_A$, and 
$$W_A\coloneqq \{(V_1,V_5)\in\Fl(1,5;V_6)~|~[V_1]\in Z_A^1, [V_5^\perp]\in Z_{\Ap}^1\}, $$
of which $W_A^\circ$ is an open subset defined later.%

\begin{table}[ht]
\centering
\small
\renewcommand{\arraystretch}{1.2}
\begin{tabularx}{\textwidth}{@{}l L L@{}}
\toprule
Choice & Assumption & Used in \\
\midrule
$A$ & $A\in\LG(\w^3V_6)_{00}$ and $C_A^{\ge 4} = \varnothing$ & Smoothness of $X_A$, Prop.~\labelcref{P:generic}, Prop.~\labelcref{P:small}, Lem.~\labelcref{L:noplane}, Lem.~\labelcref{L:star}  \\
\addlinespace
$V_4$ & $X_{A,V_4}$ is smooth & Prop.~\labelcref{P:FH}(ii), \cref{S:Huy} \\
 & $V_4$ chosen such that each of the six choices of $V_5$ satisfies the conditions below & Thm.~\labelcref{T:FH} \\
\addlinespace
$V_5$ &  $[V_5^\perp]\notin (S_A)^\vee$ & Definition of $\FH$, Prop.~\labelcref{P:FH}(ii), Lem.~\labelcref{L:S5} \\
 & $v_0\notin H$ & Prop.~\labelcref{P:FH}(i), (ii), (iv) \\
 & $S_{V_4}$ is a smooth surface & Prop.~\labelcref{P:FH}(i) \\
 & $Z_{A,V_5}\not\subset B_A\cup R_A$ & Lem.~\labelcref{L:S5} \\
\addlinespace
$V_1$ & $(V_1,V_5)\in W_A^\circ$ & Smallness of $g$, $g^\vee$, Diagram~\cref{E:DKdiagram}, Lem.~\labelcref{L:localmodel} \\
 & $[V_1]\notin B_A$ & Lem.~\labelcref{L:generalline}, Lem.~\labelcref{L:star} \\
 & the monodromy of $\pi_{V_1}$ is $\mathfrak S_5$ & Prop.~\labelcref{P:normalize} \\
 & $Y\not\cong Y^\vee$ & Lem.~\labelcref{L:phi} \\
 & $Y^\vee$ does not contain a plane & \cref{SS:conics}, Prop.~\labelcref{P:exchange}, Thm.~\labelcref{T:lambda} \\
 & $[V_1]$ smooth point of $Z_{A,V_5}$ & Lem.~\labelcref{L:S5} \\
 & a general line of $Y$ with pivot in $H$ is a general line of $Y$ & Thm.~\labelcref{T:FH} \\
\bottomrule
\end{tabularx}
\caption{Generality assumptions, in the order in which the data are chosen.}
\label{tab:generality}
\end{table}

Consider two dual Gushel--Mukai fourfolds, as in \cref{S:dual}.
Recall from \cref{SS:FHdef} that a line of $\Gr(2, V_5)$ is of the form $\IP(U_1\w U_3)$ for a unique flag $U_1\subset U_3\subset V_5$, and that we call $U_1$ the pivot and $U_3$ the carrier of the line.
We note that a line $\ell = \IP(U_1\w U_3)\subset Y$ with $U_1\neq V_1$ meets $c = Y\cap\Gr(1,V_5/V_1)$ if and only if $V_1\subset U_3$, in which case $\ell\cap c$ is the point $U_1+V_1$\,; and the lines with pivot $V_1$ are $\ell_1$ and $\ell_2$.

\begin{lem}\label{L:noplane}
Let $Y$ be a Gushel--Mukai fourfold with Lagrangian data $(V_6,V_5,A)$ such that $C_A^{\ge 4} = \varnothing$ and $A\in\LG(\w^3 V_6)_0$. Then $Y$ contains no plane.
\end{lem}
\begin{proof}
    Planes of the form $\Gr(2, U_3)$ are excluded by \cite[Thm.~4.5(c)]{DK-linear}.
    Planes of the form $\IP(U_1\w U_4)$ for $U_1\neq v_0$ are excluded by $Z_A^{\ge 3}=\varnothing$ and planes of the form $\IP(v_0\w U_4)$ are excluded by \cite[Prop.~4.5]{DK-class}.
\end{proof}

\begin{lem}\label{L:star}
Assume $A\in\LG(\w^3 V_6)_0$, $[V_1]\in Z_A^1$,  $V_1\subset V_5$, and $C_A^{\ge 4} = \varnothing$.
Let $T_i$ be the carriers of the two lines $\ell_1$, $\ell_2$. Then 
$$ \dim\left( C_A^{\ge 2}\cap\Gr(2, V_5/V_1)\right)\le 1$$
holds if and only if neither of the planes $\IP(T_1),\IP(T_2)\subset\IP(V_5)$ is contained in $Z_A$.
In particular, it holds as soon as no line of $\IP(V_6)$ contained in $Z_A$ passes through the point~$[V_1]$.
\end{lem}
\begin{proof}
Consider the subset 
$$\Lambda = \{\ell\in F_1(Y)~|~\ell\cap c\neq\varnothing, \ell\neq\ell_1,\ell_2\}. $$
Since $\ell\in\Lambda$ meets $c$, its carrier $U_3$ contains $V_1$ and since $\ell$ is contained in $Y\cap \Gr(2, U_3)$, we have $U_3\in C_A^{\geq 2}$ by \cref{SS:quadric}.
Thus, sending a line to its carrier defines a map $\Lambda\to C_A^{\geq 2}\cap\Gr(2, V_5/V_1)$.
This map is surjective onto $C_A^{\geq 2}\cap\Gr(2,V_5/V_1)\setminus\{T_1,T_2\}$, since for any $U_3\in C_A^{\geq 2}\cap\Gr(2, V_5/V_1)\setminus\{T_1,T_2\}$ the conic $Y\cap \Gr(2, U_3)$ contains a line intersecting~$c$.
Its fibres are finite by \cref{L:noplane}, showing that $\dim\Lambda=\dim(C_A^{\geq 2}\cap\Gr(2, V_5/V_1))$.

For any $x=U_2$, there are only finitely many lines with a given pivot, except if the pivot is $v_0$, and the pivots range over the line $\IP(U_2)$ by \cref{E:finitelines}.
Thus, $\Lambda$ is of dimension $1$ if there are finitely many lines through the general point of~$c$.
For $x = U_2\in\ell_i$ the line $\IP(U_2)$ is a line through $[V_1]$ in the plane $\IP(T_i)$, and every line through $[V_1]$ in $\IP(T_i)$ is of this form.
Furthermore, $v_0\in\IP(U_2)$ for at most one $x$ in each $\ell_i$. 
By \cref{E:finitelines}, if $\IP(T_i)\not\subset Z_A$ then the set of lines passing through $x$ is finite for all but finitely many $x\in\ell_i$, since the lines of the plane sextic curve $\IP(T_i)\cap Z_A$ through $[V_1]$ are finitely many. 
Conversely, if $\IP(T_i)\subset Z_A$, then for every $x = U_2\in\ell_i$ and every $U_1\in\IP(U_2)\setminus\{v_0\}$ the conic $\rho_1^{-1}(U_1)$ is singular and contains $x$, hence contains a line through $x$ with pivot $U_1$.
These lines are pairwise distinct, so the locus of lines passing through $x$ is one-dimensional for all $x\in\ell_i$ and $\dim\Lambda\ge 2$. 
Since $[V_1]\in\IP(T_i)$, it suffices to assume that no line of $\IP(V_6)$ contained in~$Z_A$ passes through $[V_1]$, completing the proof.
\end{proof}

We now show that the condition $\dim(C_A^{\ge 2}\cap\Gr(2, V_5/V_1))\le 1$ is satisfied by the general pair $(Y,Y^\vee)$ of dual Gushel--Mukai fourfolds with given Lagrangian $A$. 
Recall that
$$W_A\coloneqq \big\{(V_1,V_5)\in\Fl(1,5;V_6) \ \big\vert\ [V_1]\in Z_A^1,\ [V_5^\perp]\in Z_{\Ap}^1\big\}.$$
A point of $W_A$ is exactly a pair of dual Gushel--Mukai fourfolds $Y = Y_{A,V_5}$ and $Y^\vee = Y_{\Ap,V_1^\perp}$ satisfying~\cref{E:28}.

\begin{lem}\label{L:notuniruled}
Let $A\in\LG(\w^3V_6)_0$. The union $B_A\subset Z_A$ of the lines of $\IP(V_6)$ contained in~$Z_A$ is a proper closed subset of $Z_A$.
\end{lem}
\begin{proof}
The Fano variety of lines is projective, so $B_A$ is closed\,; it therefore suffices to show that $Z_A$ is not uniruled. 
Consider the blow-up $\Bl_{\Sigma_A}X_A$ of $X_A$ in the fixed locus $\Sigma_A$ of the involution $\iota$.
Then the involution extends to the blow-up and its quotient $\Bl_{\Sigma_A}X_A / \iota$ is the blow-up of $Z_A$ in $S_A$ and is smooth.
Indeed, since the fixed locus $\Sigma_A$ is a smooth surface, $\iota$ is locally analytically of the form $(x,y)\mapsto(x,-y)$ on $\IC^2\times\IC^2$, and the quotient of $\Bl_0\IC^2$ by $-1$ is the total space of $\calO_{\IP^1}(-2)$, that is, the blow-up of $\IC^2/\{\pm1\}$ at the origin. 
Since the symplectic form $\sigma_A$ of $X_A$ is anti-invariant, $\sigma_A^2$ induces a section of $\omega_{\Bl_{\Sigma_A}X_A / \iota}$ and $\Bl_{\Sigma_A}X_A / \iota$ is not uniruled \cite[Cor.~IV.1.11]{Kollar}, and hence neither is $Z_A$.
\end{proof}

\begin{prop}\label{P:generic}
Let $A\in\LG(\w^3V_6)_{00}$ be such that $C_A^{\ge 4} = \varnothing$, so that $\Ap\in\LG(\w^3V_6^\vee)_0$ and $C_{\Ap}^{\ge 4} = \varnothing$ as well (see \cref{SS:DK}).
Then the variety $W_A$ is irreducible of dimension $7$, and the pairs $(V_1,V_5)\in W_A$ such that
\begin{enumerate}[(i)]
\item $[V_1]\notin\Sigma_1(Y)$ and $[V_1']\notin\Sigma_1(Y^\vee)$,
\item the condition \cref{E:star} holds for $(Y,V_1)$ (and, equivalently, for $(Y^\vee,V_1')$),
\end{enumerate}
form a dense open subset $W_A^\circ\subset W_A$. For $(V_1,V_5)\in W_A^\circ$, both maps $g$ and $g^\vee$ are small.
\end{prop}
\begin{proof}
The projection $W_A\to Z_A^1$ is surjective with fibre over $[V_1]$ the open subset $Z^1_{\Ap}\cap\IP(V_1^\perp)$ of the hyperplane section $Z_{\Ap}\cap\IP(V_1^\perp)$ of $Z_{\Ap}$. 
By \cite[Lem.~2.6]{DK-linear}, $Z_{\Ap}\cap\IP(V_1^\perp)$ is an integral threefold and $Z^{\ge 2}_{\Ap}$ meets it in a curve. Since $W_A$ is defined by two hypersurface conditions, all its irreducible components have dimension $\ge 7$.
A component of dimension~$\ge 7$ must contain the general fibre, which is irreducible. Hence $W_A$ is irreducible of dimension~$7$.

Condition (i) is clearly open, and (ii) is open by upper semicontinuity of the dimension of the fibres of the projective morphism $\{(V_1,V_5,U_3) \ \vert\ V_1\subset U_3\subset V_5,\ U_3\in C_A^{\ge 2}\}\to W_A$.
It remains to show that both conditions are non-empty. 
The first is clearly non-empty, and (ii) is non-empty by \cref{L:notuniruled} and \cref{L:star}.
We also remark that condition \cref{E:star} is symmetric in $(Y, V_1)$ and $(Y^\vee, V_1')$, since the isomorphism $\Gr(3, V_6)\cong\Gr(3, V_6^\vee)$ identifies $C_A^{\geq k}$ with $C_{\Ap}^{\geq k}$ and $\Gr(2, V_5/V_1)$ with $\Gr(2, V_5'/V_1')$.
\end{proof}

\begin{cor}\label{C:commondual}
Let $A$ be as in \cref{P:generic} and let $Y_i \coloneqq  Y_{A,V_5^i}$ with $[V_5^{i\perp}]\in Z^1_{\Ap}$ and $V_5^1\neq V_5^2$, and set $V_4 \coloneqq  V_5^1\cap V_5^2$.
\begin{enumerate}[(i)]
\item If $Z_A\cap\IP(V_4)\not\subset B_A$, there exists $V_1\subset V_4$ with $(V_1,V_5^1),(V_1,V_5^2)\in W_A^\circ$.
\item If $Z_{A,V_5^1}\not\subset B_A$ and $Z_{A,V_5^2}\not\subset B_A$, there exists $[V_5^{3\perp}]\in Z^1_{\Ap}$ such that both pairs $(Y_1,Y_3)$ and $(Y_2,Y_3)$ satisfy the assumption of (i), where $Y_3 \coloneqq  Y_{A,V_5^3}$.
\item Let $Y\coloneqq Y_{A,V_5}$ and assume that $Z_{A,V_5}\not\subset B_A$.
Then $(V_1,V_5)\in W_A^\circ$ for $[V_1]$ in a dense open subset of $Z_{A,V_5}$.
\end{enumerate}
\end{cor}

\begin{proof}
(i) We follow the proof of \cite[Thm.~4.15]{DK-class}.
Since $Z_A\cap\IP(V_4)\not\subset B_A$, it has a component $D$ of dimension at least $2$ with $D\not\subset B_A$.
If $D$ is a surface, it has degree at most~$6$, so it is not contained in the integral surface $S_A$ of degree $40$ \cite[Thm.~B.2]{DK-class}.
Hence $D'\coloneqq D\cap(B_A\cup S_A\cup\Sigma_1(Y_1)\cup\Sigma_1(Y_2))$ is a proper closed subset of $D$.
By construction, any point $[V_1]\in D\setminus D'$ satisfies condition (i) of \cref{P:generic} and condition (ii) of \cref{P:generic} holds for both pairs by \cref{L:star}.

(ii) Projecting away from $[V_5^{1\perp}]$ on $Z_{A^\perp}$ defines a dominant map $Z_{A^\perp}\dashrightarrow\IP((V_5^1)^\vee)$, since $[V_5^{1\perp}]$ is a smooth point of $Z_{A^\perp}$.
Hence $Z_A\cap\IP(V_5^1\cap V_5^3)$ is a general hyperplane section of $Z_{A,V_5^1}$ for general $[V_5^{3\perp}]$. 
By \cite[Lem.~2.6(b)]{DK-linear}, $Z_{A,V_5^1}$ is an integral threefold. 
Since $Z_{A,V_5^1}\not\subset B_A$, $Z_A\cap\IP(V_5^1\cap V_5^3)$ is not contained in $B_A$.
The same argument applies to $V_5^2$ and since both conditions are open and non-empty in $Z_{A^\perp}^1$, which is irreducible, there exists some $[V_5^{3\perp}]$ as in (ii).

(iii) The points $[V_1]$ with $(V_1,V_5)\in W_A$ form the open subset $Z^1_A\cap\IP(V_5)$ of the irreducible threefold $Z_{A,V_5}$.
The locus $\Sigma_1(Y)$ is the single point $v_0$ by \cref{SS:quadric}, so condition (i) of \cref{P:generic} fails for at most one $[V_1]$, and the two conditions of \cref{P:generic}(i) are equivalent to each other, as in the proof of \cite[Thm.~4.15]{DK-class}.
Hence, condition \cref{E:star} holds for both pairs as soon as $[V_1]\notin B_A$ by \cref{L:star}.
Since $Z_{A,V_5}$ is irreducible and not contained in $B_A$, both conditions are satisfied on a dense open subset.
\end{proof}

\begin{prop}\label{P:generality}\hfill
\begin{enumerate}[(i)]
\item If $A\in\LG(\w^3V_6)_{00}$ is general, then for $V_4$ in a dense open subset of $\Gr(4,V_6)$, every hyperplane $V_5\supset V_4$ with $[V_5^\perp]\in Z_{\Ap}$ satisfies $[V_5^\perp]\in Z_{\Ap}^1$, and for $[V_1]$ in a dense open subset of $Z_{A,V_5}$, all the assumptions of \cref{tab:generality} hold.
\item The set of pairs $(A,V_4)\in\LG(\w^3V_6)_{00}\times\Gr(4,V_6)$ for which $V_1$ and $V_5$ can be chosen as in \cref{tab:generality} contains a dense open subset.
\end{enumerate}
\end{prop}

\begin{proof}
Denote by $\LG^\circ\subset\LG(\w^3V_6)_{00}$ the dense open subset where $C_A^{\ge 4} = \varnothing$, and consider
$$\calW \coloneqq  \{(A,V_1,V_5)\in\LG^\circ\times\Fl(1,5;V_6) \mid (V_1,V_5)\in W_A\}.$$
It is open in the subvariety of $\LG^\circ\times\Fl(1,5;V_6)$ cut out by the two divisorial conditions $[V_1]\in Z_A$ and $[V_5^\perp]\in Z_{\Ap}$, so all components of $\calW$ have dimension at least $55+9-2 = 62$.
The fibres of $\calW$ over $\LG^\circ$ are the irreducible $7$-dimensional varieties $W_A$ of \cref{P:generic}.
Hence every component of $\calW$ dominates $\LG^\circ$ and contains the general fibre, so $\calW$ is irreducible.
The assumptions involving only $A$ and $(V_1,V_5)$ are open in $\calW$. 
They are non-empty: $[V_5^\perp]\notin (S_A)^\vee$ since $(S_A)^\vee$ does not contain $Z_{\Ap}$ \cite[\S 5.1]{DK-linear}, and $(V_1,V_5)\in W_A^\circ$ by \cref{P:generic}.
Hence for $A$ general they hold on a dense open subset of $W_A$, and we fix such an $A$.
We note that the assumption that $[V_1]$ is a smooth point of $Z_{A,V_5}$ follows from $(V_1, V_5)\in W_A^\circ$.
 
Consider the varieties
$$T \coloneqq  \{(V_1,V_4,V_5) \mid (V_1,V_5)\in W_A,\ V_4\subset V_5\},\quad T_0 \coloneqq  \{(V_4,V_5) \mid V_4\subset V_5,\ [V_5^\perp]\in Z^1_{\Ap}\}.$$
The variety $T$ is irreducible of dimension $11$, since it is a $\IP^4$-bundle over $W_A$ and $T_0$ is irreducible of dimension $8$, since it is a $\IP^4$-bundle over $Z_{A^\perp}^1$.
The fibre of $T\to T_0$ over $(V_4,V_5)$ is $Z^1_{A,V_5}$, which is irreducible, since it is an open subset of $Z_{A,V_5}$, which is irreducible by \cite[Lem.~2.6(b)]{DK-linear}.
The morphism $T_0\to \Gr(4, V_6)$ is dominant and generically finite, since hyperplanes containing $V_4$ form a line which meets $Z_{A^\perp}$ in $6$ points.
 
All of the assumptions on $V_4$ and $V_5$ are open in $T_0$ and non-empty.
Indeed, $X_{A,V_4}$ is smooth for $V_4$ general by Bertini applied twice to the base-point-free linear system~$|f_A^*\calO(1)|$, and $v_0\notin H$ is clearly open.
For fixed $V_5$, the surface $S_{V_4}$ is smooth for general~$V_4$ by Bertini--Kleiman, since $S_{V_4}$ is the zero locus of a section of $\calU_Y^\vee$ and $\calU_Y^\vee$ is generated by~$V_5^\vee$.
Finally, $B_A\cup R_A$ has finitely many $3$-dimensional components, and the integral sextic threefold $Z_{A,V_5}$ spans $\IP(V_5)$, so $Z_{A,V_5}$ is one of these components for at most finitely many~$V_5$.
Since $(S_A)^\vee\cap Z_{A^\perp}$ has dimension at most $3$, the locus $E\subset T_0$ where one of these assumptions fails is a proper closed subset, so $\dim E\le 7$.
 
The assumptions on $V_1$ are constructible conditions on $T$ and we show that the locus $B\subset T$ where one of them fails has dimension at most $10$.
Indeed, by the choice of $A$, this follows for $Y^\vee$ not containing a plane from \cref{L:noplane}, for lying in $W_A^\circ$ by \cref{P:generic}, and for the monodromy of $\pi_{V_1}$ being $\mathfrak{S}_5$ by \cref{L:S5}.
The fibres of $T\to Z^1_A$ have dimension $7$, so the preimage of $B_A$ has dimension at most $10$.
By \cite[Thm.~3.10]{DK-class}, an isomorphism $Y\cong Y^\vee$ is induced by a linear isomorphism $g\colon V_6\to V_6^\vee$ with $g(A) = \Ap$ and $g(V_5) = V_1^\perp$, and these form, up to scalars, a coset of the stabiliser of $[A]$ in $\PGL(V_6)$.
Since  this group is finite by \cite[Prop.~B.9]{DK-class}, only finitely many $[V_1]$ satisfy~$Y\cong Y^\vee$ for fixed $V_5$.
For a fixed $(V_1,V_5)$ and any open $U\subset F_1(Y)$, $F_H$ is contained in $F_1(Y)\setminus U$ only if it is an irreducible component of $F_1(Y)\setminus U$, since $F_H$ is irreducible. 
Since $F_H$ determines $H$ by being the smallest linear subspace of $\IP(V_6)$ containing the image of $F_H$ under the pivot map, this can only happen for finitely many $H$.
Hence $\dim B\leq 10$.
Now, let $E_B\subset T_0$ be the set of points over which the intersection of $B$ and $Z_{A,V_5}^1$ is of dimension $3$.
This is a constructible set and $\dim E_B+3\leq\dim B$, so we have $\dim E_B\leq 7$.
 
The images in $\Gr(4,V_6)$ of $E$, of $E_B$, and of the locus of pairs $V_4\subset V_5$ with $[V_5^\perp]\in Z^{\ge 2}_{\Ap}$, which has dimension $2+4 = 6$, are constructible of dimension at most $7$.
For $V_4$ outside the closure of their union, every hyperplane $V_5\supset V_4$ with $[V_5^\perp]\in Z_{\Ap}$ gives a point of $T_0\setminus(E\cup E_B)$, and then a general $[V_1]\in Z^1_{A,V_5}$ gives a point of $T\setminus B$. This proves (i).

For (ii), note that the set of pairs $(A,V_4)$ for which $V_1$ and $V_5$ can be chosen as in \cref{tab:generality} is constructible, and that, by (i), its fibre over a general~$A$ contains a dense open subset of $\Gr(4,V_6)$.
It is therefore dense in the irreducible variety $\LG(\w^3V_6)_{00}\times\Gr(4,V_6)$, hence contains a dense open subset.
\end{proof}

\addcontentsline{toc}{section}{References}
\bibliographystyle{alpha}
\bibliography{references}

\medskip \medskip

\noindent Robert Laterveer\\
\noindent{CNRS - IRMA, Universit\'e de Strasbourg, France}\\
\medskip \noindent \texttt{laterv@math.unistra.fr}

\noindent Carl Mazzanti\\
\noindent{Fakult\"at f\"ur Mathematik, Universit\"at Bielefeld, D-33501 Bielefeld, Germany}\\
\medskip \noindent \texttt{cmazzanti@math.uni-bielefeld.de}

\noindent Charles Vial\\
\noindent{Fakult\"at f\"ur Mathematik, Universit\"at Bielefeld, D-33501 Bielefeld, Germany}\\
\medskip \noindent \texttt{vial@math.uni-bielefeld.de}

\end{document}